%% file: DGMRxMHDSlabs_arXiv.tex
\documentclass{article}
\usepackage{arxiv}
\input{preamble_arxiv}

\title{Discontinuous Galerkin Method for MRxMHD in Cartesian Slabs}
\author{%
Rongping Tang\textsuperscript{1}, Kenneth Duru\textsuperscript{2}, Dean Muir\textsuperscript{3},\\
\bfseries Matthew Hole\textsuperscript{1}, Arash Tavassoli\textsuperscript{1}\\[0.5em]
\normalfont\small\textsuperscript{1}Mathematical Sciences Institute, Australian National University,\\
\normalfont\small Canberra ACT 2601, Australia\\
\normalfont\small\textsuperscript{2}University of Texas at El Paso\\
\normalfont\small\textsuperscript{3}Max-Planck Institute for Plasma Physics, Garching}
\date{}
\renewcommand{\shorttitle}{DG Method for MRxMHD in Cartesian Slabs}

\begin{document}
\maketitle

\begin{abstract}
Multi-region relaxed magnetohydrodynamics (MRxMHD) models a plasma as a finite set of Taylor-relaxed regions separated by ideal-MHD interfaces with force balance imposed across each interface. We develop a continuous weak residual formulation for fixed-interface Cartesian slabs that prescribes toroidal fluxes and one-sided rotational transforms. Under a regional non-resonance assumption, continuous residual stability ensures uniqueness of an existing admissible strong equilibrium. We then discretise the residual using an interior-penalty discontinuous Galerkin (DG) method that enforces the force balance condition through nonlinear interface terms. Numerical tests against an exact MRxMHD family derived from a smooth ideal-MHD equilibrium demonstrate high-order DG convergence and decreasing force-balance error at fixed plasma interfaces. Increasing the number of plasma volumes shows first-order convergence of the magnetic field to the ideal-MHD reference, with DG and model errors measured separately.
\end{abstract}

\section{Introduction} \label{sec:introduction}
In toroidal confinement fusion, equilibrium solutions to the idealised magneto-hydrodynamics (MHD) equations are often sought in order to approximate the magnetic field line geometry.
Equilibrium codes such as Variational Moments Equilibrium Code (VMEC) \cite{VMEC_Hirshman_83}, DESC
\cite{DESC_20}, and Galerkin Variational Equilibrium Code (GVEC) \cite{GVEC_25} assume that the plasma consists of a continuous family of nested toroidal magnetic flux surfaces, with the pressure prescribed as a continuous flux function. VMEC and DESC are widely used in stellarator optimisation to compute equilibria efficiently for many candidate boundary shapes. However,
frozen flux preserves the assumed nested topology and excludes islands and chaos. The parallel current can also be singular at rational surfaces in non-axisymmetric equilibria \cite{rosenbluth1973nonlinear, rodriguez_islands_2021}.
Multi-region relaxed magneto-hydrodynamics (MRxMHD)
builds on earlier models of relaxed plasma--vacuum systems and stepped-pressure
equilibria~\cite{Spies01_relaxedplasmavac,Spies01_relaxedplasmavacwithpressure,
KaiserUecker04_RelaxedCylinders,Hole04_cylinder} by requiring nested magnetic
flux surfaces only at the interfaces separating a finite number of Taylor-relaxed
plasma subvolumes. Within each plasma subvolume, the plasma pressure is constant and the magnetic field satisfies a Beltrami equation, while
the interfaces are magnetic flux surfaces where jumps in plasma
pressure are balanced by jumps in magnetic pressure. Since the field-line topology within each subvolume is unconstrained, MRxMHD allows nested surfaces, magnetic islands, or chaotic regions in its relaxed regions \cite{Hudson_12,Qu_2020}. 

The Stepped Pressure Equilibrium Code (SPEC) \cite{Hudson_12} computes MRxMHD equilibria using spectral representations of Beltrami fields in each plasma region and optimises the geometry of plasma interfaces such that the force balance condition $\llbracket p + 1/2 |B|^2 \rrbracket = 0$ is satisfied on interfaces \cite{Hudson_12,Hudson_2020,Qu_2020}. Verification studies of SPEC include stellarator geometries
\cite{Loizu_SPECverification_16}, free-boundary equilibria
\cite{Hudson_2020,Hudson_FreeBoundaryVerification_VMEC_DESC_SPEC_25},
and convergence of interface geometry towards ideal-MHD flux surfaces
as the number of relaxed regions increases \cite{Dennis_InfiniteInterface_13}. Improved coordinate parameterisation and Zernike radial bases increase the accuracy and robustness of the
Beltrami solver in the core volume containing the coordinate axis
\cite{Qu_2020}. 
SPEC has also been used for predicting the saturated width of classical tearing modes in a force-free slab and a cylindrical tokamak model, as well as for bootstrap-driven neoclassical tearing modes in a slab \cite{Loizu_Tearing_20, Loizu_Bonfiglio_Tearing_23, Balkovic_Neoclassical_Tearing_25}.
The newly developed Stepped Pressure Equilibrium Code The Revised Edition (SPECTRE) retains SPEC's Beltrami solver while improving the robustness of the interface optimisation through physical-space force evaluation and trust-region least-squares minimisation \cite{Balkovic_Loizu_Lanti_Smiet_Lazzati_Ramasamy_Goodman_Geiger_Graves_2026}.

In each annular plasma region, the Beltrami solver used by SPEC~\cite{Qu_2020} expands the magnetic vector potential in a global Chebyshev-Fourier basis. Malhotra et al. benchmarked the Chebyshev-Fourier Beltrami system
in Wendelstein 7-X (W7-X) geometry. They found that ill-conditioning prevented further refinement of the magnetic field solution as they increased the poloidal and toroidal resolution. They therefore suggested a boundary integral method with spectral surface
discretisation that improved convergence~\cite{BIEST_2}. SPECTRE uses the same Beltrami solver as SPEC~\cite{Balkovic_Loizu_Lanti_Smiet_Lazzati_Ramasamy_Goodman_Geiger_Graves_2026} and this solver was also suspected to hinder the convergence in highly shaped stellarator geometries~\cite{SPECTRE_discussion}.
MRxMHD extensions with flow
\cite{qu_flow_2020,Tavassoli_Hudson_Qu_Hole_2026}
and pressure anisotropy \cite{MRxMHD_anistropyflow_14} introduce
additional nonlinearity, as do related near-ideal relaxed-MHD
formulations \cite{Dewar_Qu_2022,Arash_25}. These models are therefore
more susceptible to developing local structures within plasma
volumes. Such structures are difficult to resolve with global
spectral expansions. Hence, a novel numerical framework with an improved Beltrami solver which can resolve local structures is deemed valuable.

A promising approach is to use local approximation spaces for regional Beltrami fields and enforce force balance and constraints through a weak formulation.  Discontinuous Galerkin (DG) methods can use curved, boundary-fitted meshes to represent complex stellarator geometries such as that of W7-X and support mesh and polynomial order refinement within each relaxed region. 
Aligning plasma interfaces with element boundaries allows magnetic-field
jumps to be retained and nonlinear force balance to be imposed weakly \cite{Beatrice_DGElliptic_08,Hesthaven_nodal_08}.
Each DG element carries its own degrees of freedom and exchanges numerical fluxes and penalty terms across shared faces, giving discrete DG operators a sparse structure and a fixed communication pattern. Combining this locality with matrix-free preconditioning can make DG better suited to GPU-accelerated iterative methods \cite{cui_multilevel_2025} than a global Chebyshev--Fourier method~\cite{Hudson_12}. This local approximation also offers a route to modelling the extensions to MRxMHD mentioned above.

In this paper, we study the fixed-interface MRxMHD state problem in a one-dimensional (1D) Cartesian slab geometry. This is an initial step towards the development of a DG-based numerical framework for computing MRxMHD equilibria. For fixed plasma interfaces and regional helicity multipliers $\mu_l$,
we construct a constrained weak residual formulation of slab MRxMHD
with prescribed toroidal fluxes and one-sided rotational transforms.
Under regional non-resonance, a broken $H^2$ residual-to-state estimate establishes uniqueness of an existing admissible strong
equilibrium. We develop an interior-penalty DG (IPDG) spectral-element
discretisation with reconstructed interface data and solve the
nonlinear system. Tests against an exact MRxMHD family derived from a smooth ideal-MHD
equilibrium demonstrate high-order DG convergence at fixed plasma
interfaces. They also show first-order field convergence to the ideal-MHD
reference as the number of plasma volumes increases.

The rest of this work is organised as follows. Section~\ref{sec:Mathematical Model and analysis} formulates
the slab equilibrium problem in terms of a constrained residual and establishes
continuous stability and uniqueness. This residual provides the basis for the DG
discretisation and nonlinear solver in Section~\ref{sec:The DG Method and Analysis}.
In Section~\ref{sec:numerical_experiments}, we construct a family of exact
MRxMHD equilibria to assess discretisation and model convergence separately.

\section{Mathematical model and analysis}\label{sec:Mathematical Model and analysis}
In this section, we study stability and uniqueness for the MRxMHD equilibrium
problem in a Cartesian slab with fixed interfaces. Starting from the reduced model in Section~\ref{sec:slab_model}, we construct the constrained weak residual and establish its regularity in the
ambient field space (Sections~\ref{sec:constrained_residual}
and~\ref{sec:residual_regularity}). For the stability analysis, we construct a residual norm from the volume--trace decomposition of the constrained weak residual (Section~\ref{sec:strong_constraint_operator}). The regional Helmholtz operator defines the
volume functional, and the force balance and endpoint conditions are enforced by the
trace functional. Under regional non-resonance (see~\eqref{eq:constrained_determinant}),
the Helmholtz inverse estimate of Lemma~\ref{lemma:strong_isomorphism} bounds the broken $H^2$ field error by the full residual
norm and implies uniqueness among admissible strong equilibria
(Section~\ref{sec:continuous_stability}).

\subsection{Model problem: MRxMHD equilibrium in Cartesian slabs} \label{sec:slab_model}
\begin{figure}[t]
    \centering
    \input{slab_mrxmhd_geometry.tex}
    \caption{\small Schematic of the fixed-interface MRxMHD configuration
    in Cartesian slab geometry. The magnetic field
    $\bm B(x)=B_y(x)\bm e_y+B_z(x)\bm e_z$ varies only with the radial
    coordinate $x$.}
    \label{fig:slab_mrxmhd_geometry}
\end{figure}
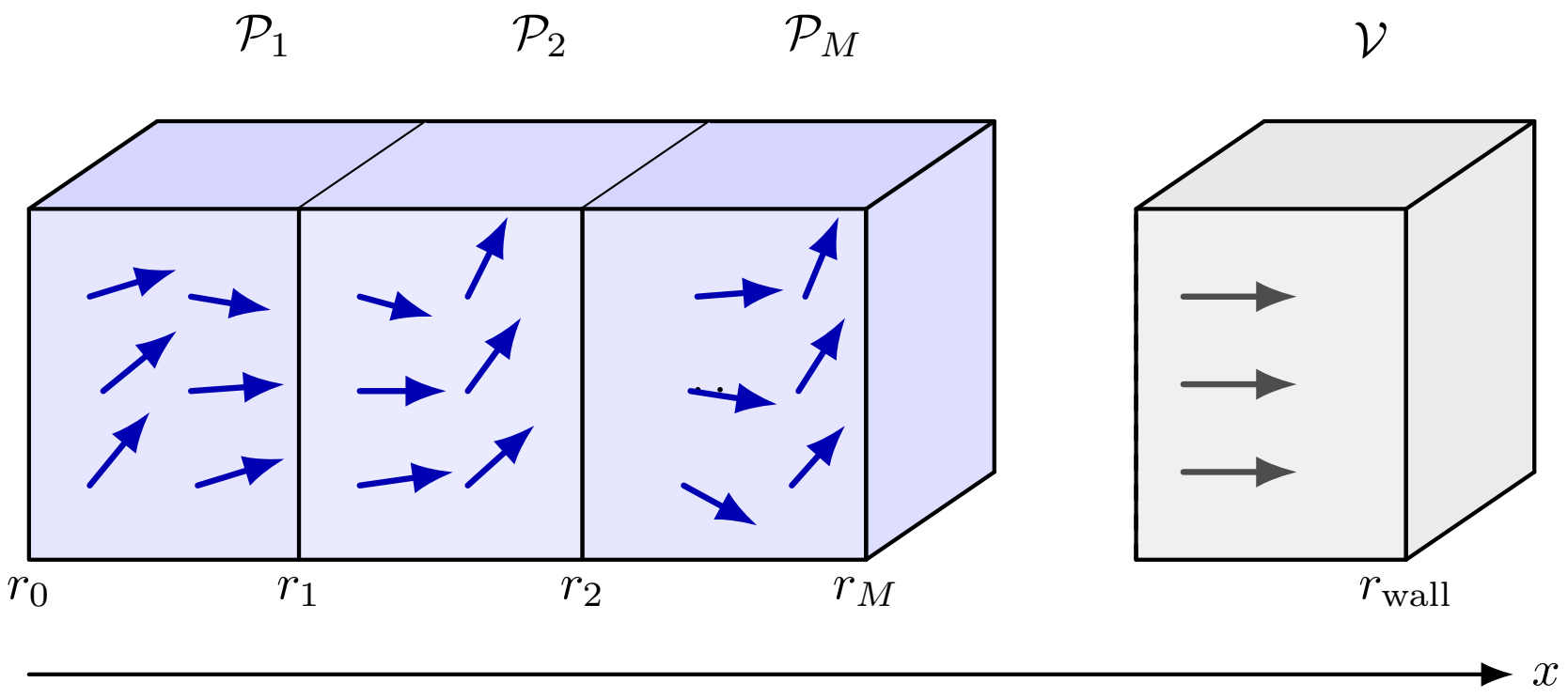

We consider the MRxMHD model in a fixed Cartesian-slab geometry \cite{MRxMHDSlowBoundaries_17}. Let
\begin{align}
    r_0<r_1<\cdots<r_M<r_{\mathrm{wall}},
\end{align}
and define the $l$-th plasma interval by
\begin{align}
    \Omega_l=(r_{l-1},r_l),
    \qquad l=1,\ldots,M.
\end{align}
A schematic description  of the fixed-interface  Cartesian-slab configuration is shown in Figure~\ref{fig:slab_mrxmhd_geometry}.
The corresponding three-dimensional plasma volumes are denoted by
$\mathcal P_l$. The plasma interfaces are
$\mathcal I_l=\{x=r_l\}$ for $l=1,\ldots,M-1$, and
$\mathcal I_M=\{x=r_M\}$ is the fixed plasma--vacuum interface. The vacuum
occupies $\mathcal V=(r_M,r_{\mathrm{wall}})$ where $r_{\mathrm{wall}}$ is the fixed perfectly conducting wall. The $y$ and $z$ directions represent the poloidal and toroidal directions and are
periodic with lengths $2\pi a$ and $2\pi R_0$. The constants $a>0$ and $R_0>0$ are the minor and major radii of the fusion device, respectively.

The MRxMHD equilibrium is obtained by minimising the MRxMHD total energy functional $\mathcal{W}$ subject to the geometry $\vb{x}$ of plasma interfaces $\mathcal{I}_l$:
\begin{align} \label{MRxMHDEnergy}
\mathcal{W} [ \vb{x} ] = \sum\limits_{l} \mathcal{W}_l = \sum\limits_{l} \Big( U_l - \mu_l \frac{H_l}{2} - \nu_l M_l \Big),
\end{align}
where in each plasma region $\mathcal{P}_l$, $U_l$ is the potential energy, $H_l$ is the magnetic helicity, $M_l$ is the mass and $\mu_l, \nu_l$ are the corresponding Lagrange multipliers:
\begin{align}
    U_l = \int_{\mathcal{P}_l} \left( \frac{p}{\gamma-1} + \frac{B^2}{2 \mu_0} \right)\;dv, \nonumber \quad
    H_l = \int_{\mathcal{P}_l} \vb{A} \cdot \vb{B} \;dv, \nonumber \quad
    M_l = \int_{\mathcal{P}_l} p^{1 / \gamma} \; dv.
\end{align}
Here $\mu_0$ is the vacuum permeability, $\gamma$ is the adiabatic index and $\vb{A}$ is the vector potential of $\vb{B}$ such that $\vb{B}=\curl{\vb{A}}$ in each plasma region $\mathcal{P}_l$ with constant plasma pressure $p_l$.  The stationarity conditions obtained from the first variation of the MRxMHD energy functional $\mathcal{W}$ yield the following equations
\begin{subequations}
\label{eq:MRxMHD_equilibrium}
\begin{align}
    \mathcal P_l:\qquad
    &\nabla\times\bm B=\mu_l \bm B,
     \qquad p_l=\mathrm{constant},
    \label{eq:Beltrami_general}
    \\
    \mathcal I_l:\qquad
    &\bm B \cdot\bm n=0, 
    \label{eq:interface_normal}
    \\
    &\left\llbracket p +\frac12 B^2\right\rrbracket_l=0,
    \label{eq:interface_force}
    \\
    \mathcal V:\qquad
    &\nabla\times\bm B=\bm0,
    \qquad \nabla\cdot\bm B=0,
    \label{eq:vacuum_general}
\end{align}
\end{subequations}
with $\bm B\cdot\bm n=0$ on the conducting wall at  $x=r_{\mathrm{wall}}$ \cite{Hole04_cylinder,Hudson_12}, where $\left\llbracket a\right\rrbracket_l:= a_{l+1}- a_{l}$ defines the jump of scalar fields across the interface $ \mathcal I_l$.

In each plasma volume $\mathcal P_l$, the magnetic field maps
a point $(x,y,z)$ to a vector $\bm B(x,y,z)=(B_x,B_y,B_z)\in\mathbb R^3$.
Here $x\in\Omega_l=(r_{l-1},r_l)$ is the radial coordinate normal to the
interfaces. The one-dimensional slab model assumes the field components depend only on $x$. The radial component of the Beltrami equation~\eqref{eq:Beltrami_general} then
gives $\mu_l B_x=\partial_y B_z-\partial_z B_y=0$. Since $\mu_l\ne0$,
the field is tangential and takes the form
\begin{align}
     \mathcal P_l:\qquad \bm B(x)=B_{y}(x)\bm e_y+B_{z}(x)\bm e_z,
\end{align}
and $\div \vb{B}  =0$ is automatically satisfied. 
The regional toroidal and poloidal fluxes and the inner-side rotational transform in the slab geometry are defined by
\begin{align}
    \psi_l^t
    &=2\pi a\int_{r_{l-1}}^{r_l} B_{z}(x) \diff x,
    &
    \psi_l^p
    &=2\pi R_0 \int_{r_{l-1}}^{r_l}B_{y}(x) \diff x,
    \label{eq:slab_flux_definitions}
    \\
    \iota_l^-
    &=\frac{R_0}{a}\frac{B_y(r_l^-)}{B_z(r_l^-)}.
    \label{eq:slab_transform_definition}
\end{align}
By differentiating the Beltrami equation with respect to $x$ and using the above relations, we can decouple and reduce the problem to
\begin{subequations}
    \begin{alignat}{2}
    \mathcal{P}_l:\quad&
        - B''_y(x) =\mu_l^2 B_y,
        \label{eq:reduced}
        \\
    \mathcal{I}_l:\quad&
        \llbracket p \rrbracket_l + 
        \left \llbracket \frac{|B_y(r_l) |^2}{2}
        +\frac{ |B'_y(r_l) |^2}{2 \mu^2} \right \rrbracket=0,
        \label{eq:fb}
        \\
        &B_y(r_l^+)=B_y(r_{l+1}^-)
        -\frac{\mu_{l+1}}{2\pi a}\psi_{l+1}^t,
        \label{bc:dc1}
        \\
        &B'_y(r_l^-)=\frac{R_0}{a}\frac{\mu_l}{\iota_l^-}
        B_y(r_l^-),
        \label{bc:dc2}
        \\
        &B'_y(r_l^+)=\frac{R_0}{a}
        \frac{\mu_{l+1}}{\iota_{l+1}^-}B_y(r_{l+1}^-)
        +\frac{\mu_{l+1}^2}{2\pi R_0}\psi_{l+1}^p,
        \label{bc:dc3}
    \end{alignat}
\end{subequations}
where
\begin{align}
    \left \llb \frac{|B_y(r_l)|^2}{ 2 } \right \rrb =  \frac{|B_y(r^+_{l})|^2 - |B_y(r^-_{l})|^2}{ 2}, \nonumber
    \qquad 
    \left \llb \frac{|B'_y(r_l)|^2}{ 2 \mu^2} \right \rrb =  \frac{|B'_y(r^+_{l})|^2}{ 2 \mu^2_{l+1}} - \frac{|B'_y(r^-_{l})|^2}{ 2 \mu^2_{l}}. \nonumber
\end{align}
Here, the Lagrange multiplier $\mu_l$, the toroidal fluxes $\psi^t_l$, and the inner-side rotational transforms $\iota_l^-$ are prescribed.  $B_y$ is treated as a state variable and $B_z$ can be reconstructed by the Beltrami relation $B_z = \frac{1}{\mu_l} B_y'$.
The regional poloidal fluxes $\psi^p_l$ are reconstructed using \eqref{eq:slab_flux_definitions} and self-consistent magnetic helicities $H_l$ are reconstructed \emph{a posteriori} \cite{Hudson_12}. 
In the vacuum region, both magnetic-field components are
constant and determined by the prescribed vacuum fluxes:
\begin{align*}
    \mathcal V:\qquad
    B_y
    &\equiv
    \frac{1}{2\pi R_0}\frac{\psi_{\mathcal V}^p}
    {r_{\mathrm{wall}}-r_M},
    &
    B_z
    &\equiv
    \frac{1}{2\pi a}\frac{\psi_{\mathcal V}^t}
    {r_{\mathrm{wall}}-r_M}.
\end{align*}

\subsection{The MRxMHD residual operator } \label{sec:constrained_residual}
The reduced slab model \eqref{eq:reduced}--\eqref{bc:dc3} consists
of a linear Helmholtz equation in each plasma volume and a
nonlinear force-balance condition at each plasma interface.
It also imposes two physical constraints: the prescribed
toroidal fluxes and inner-side rotational transforms. We formulate this reduced MRxMHD equilibrium problem as a residual equation 
\begin{align}\label{eq:nonlinearF}
    F(B_y) = 0,
\end{align}
for some nonlinear functional $F$ which will be constructed below. 
Throughout the residual analysis, the
prescribed parameters satisfy $\mu_l\ne0$ and $\iota_l^-\ne0$.
For interface traces, we use
\[
 \{v(r_l)\}:=\tfrac12\bigl(v(r_l^+)+v(r_l^-)\bigr),\qquad
 \llb v(r_l)\rrb:=v(r_l^+)-v(r_l^-).
\]

We first define the local constrained domain. Since the interface conditions involve both the traces $B_y(r_l^{\pm})$ and their derivatives $B'_y(r_l^{\pm})$, the ambient space is the direct sum of broken Sobolev spaces equipped with the broken $H^2$-norm:
\begin{align}
    V = \bigoplus_{l=1}^{M} H^2(\Omega_l), \qquad
    \broken{v}_{H^2} :=  \left(\sum\limits_{l=1}^{M} \int_{\Omega_l} |v_l|^2 + |v'_l|^2 + |v''_l|^2 \diff x \right)^{1/2} \;
    \forall v \in V, \label{def:brokenH2_norm}
\end{align}
where $v_l=v|_{\Omega_l}$. 

At each interface, the force balance condition \eqref{eq:fb} enforces the continuity of the sum of plasma pressure and magnetic pressure.  In this paper, we consider finitely many interfaces $r_l$ for $l = 1, 2, \cdots, M-1$  with a fixed plasma boundary at $r_{M}$ and assume $\{ B_y(r_l)  \} \neq 0$ for all $l = 1, 2, \cdots, M-1$. We first introduce the denominator non-degeneracy set:
\begin{align}
    S_{d_{\min}} := \Big\{ B_y \in V: \min\limits_{1 \leq l \leq M-1} |\{ B_y(r_l) \} | > d_{\min}>0 \Big\}. \label{def:adm_set}
\end{align}
We define a local admissible solution set within $ S_{d_{\min}} $ by imposing a uniform bound on the broken \(H^2\) norm: 
\begin{align} \label{def:admissible_sol}
S_{R, d_{\min}} := \Big\{ B_y \in V: \broken{B_y}_{H^2} < R \Big\} \cap S_{d_{\min}}.
\end{align}
We impose the prescribed toroidal fluxes $ \psi_l^t$  and inner-side rotational transforms $ \iota_l^-$ as essential constraints
\begin{align} \label{eq:affine_constraints}
G_l(B_y) = 0, \quad H_l(B_y) = 0, \qquad l=1,\cdots,M
\end{align}
where
\begin{align}
G_l(B_y) &:= B_{y,l}(r^{-}_l) - B_{y,l}(r^{+}_{l-1}) - \frac{\mu_l}{2 \pi a} \psi^{t}_l \label{def:G_l}, \\
H_l(B_y) &:= B'_{y,l}(r^{-}_l)- \frac{R_0}{a}\frac{\mu_l}{\iota^{-}_l} B_{y,l}(r^{-}_l) \label{def:H_l},
\end{align}
with $B_{y,l} = B_y |_{\Omega_l}$.

Note that $G_l$ and $H_l$ are affine trace maps; that is, for $w \in V$ we have  the homogeneous variations
\begin{align}
    DG_l[w] &= w_l(r_l^-)-w_l(r_{l-1}^+), \label{eq:DG_l} \\
    DH_l[w] &= w_l'(r_l^-) - \frac{R_0}{a}\frac{\mu_l}{\iota_l^-} w_l(r_l^-). \label{eq:DH_l}
\end{align}
For a reference equilibrium state satisfying \eqref{eq:affine_constraints}:
\begin{align}
B_y^* \in S_{R, d_{\min}}, \quad G_l(B^*_y) = 0, \quad H_l(B^*_y) = 0, \qquad l=1,\cdots,M,
\end{align}
we set the constraint spaces
\begin{align}
    K &:= \left\{ w\in V: DG_l[w]=0,\; DH_l[w]=0,\; l=1,\dots,M\right\}, 
    \label{def:K} \\ 
    B_y^*+K &:= \left\{ B_y^*+w:\; w\in K \right\} = \{B_y\in V:B_y-B_y^*\in K\} .
    \label{def:affine_constraint_space}
\end{align}
The local constrained admissible set is then
\begin{align}
    U(B_y^*) := S_{R,d_{\min}}\cap(B_y^*+K). 
    \label{def:local_constrained_domain}
\end{align}

We now construct the linear weak form for the Helmholtz equation with Dirichlet boundary conditions via Nitsche's method \cite{Ern_fem_21}. For $B_y, v \in V$, we consider the bilinear form derived from the linear Beltrami equation \eqref{eq:reduced}
\begin{align}
\begin{split}
        a_{lin}(B_y, v) &=  \sum\limits_{l=1}^{M} \int_{\Omega_l} B_y'(x) v'(x)  \diff x - \sum\limits_{l=1}^{M} \mu_l^2 \int_{\Omega_l} B_y(x) v(x) \diff x  \\
  &\quad+ \sum\limits_{l=1}^{M-1} \{ B_y'(r_l) \} \llbracket v(r_l) \rrbracket 
  + B_y'(r_0)v(r_0)-B_y'(r_M)v(r_M) \nonumber \\
  & + \epsilon \sum\limits_{l=1}^{M-1} \llbracket B_y(r_l) \rrbracket \{ v'(r_l) \}
  + \sum\limits_{l=1}^{M-1} \tau_l \llbracket B_y(r_l) \rrbracket \llbracket v(r_l) \rrbracket \\
  &\quad +   \epsilon B_y(r_0)v'(r_0)  - \epsilon B_y(r_M)v'(r_M) + \tau_{0} B_y(r_0) v(r_0) + \tau_{M} B_y(r_M) v(r_M),
\end{split}\\
\intertext{and}
  L(v) & = \epsilon B^{*}_y(r_0) v'(r_0) - \epsilon B^{*}_y(r_M) v'(r_M) + \tau_0  B^{*}_y(r_0) v(r_0) + \tau_{M}  B^{*}_y(r_M) v(r_M).
\end{align}
We choose $\epsilon \in \{ -1, 0, 1 \}$ and fixed positive penalties $\tau_l > 0 $ and the choice $\epsilon=1$ makes the bilinear form symmetric. The penalty parameter $\tau_l\in\mathbb{R}^+$ at interfaces and boundaries is taken sufficiently large to balance consistency, symmetrisation and boundary terms. Define the parameters
\[
    \mu_{\min} := \min_{1\le l\le M}|\mu_l|>0,
    \qquad
    \mu_{\max} := \max_{1\le l\le M}|\mu_l|,
    \qquad
    \tau_{\max} := \max_{0\le l\le M}\tau_l.
\]
This bilinear form induces a bounded linear operator 
\begin{align}
    \mathcal{A}: V \to V', \quad \langle \mathcal{A}(B_y), v \rangle := a_{lin}(B_y, v), \quad B_y, v \in V.
\end{align} 

For each plasma interface at $r_l$ and $B_y \in S_{R, d_{\min}}$, we define
\begin{align}
    \Theta_l (B_y):= \frac{ \llb p \rrb_l + \llb  (2 \mu^2)^{-1}  |B_y'(r_l)|^2 \rrb}{ \{ B_y(r_l)\} }, \qquad l = 1, \cdots, M-1. \label{def:interf_force}
\end{align}
Then we represent the nonlinear operator $\mathcal{N}: S_{R, d_{\min}} \to V'$ by the duality pairing:
\begin{align}
    \langle \mathcal{N}(B_y), v \rangle & := a_{nl}(B_y, v) =  \sum\limits_{l=1}^{M-1} \llbracket B_y'(r_l) \rrbracket \{ v(r_l) \} + \epsilon \sum\limits_{l=1}^{M-1} \Theta_l(B_y) \{ v'(r_l) \}+ \sum\limits_{l=1}^{M-1} \tau_l \Theta_l(B_y) \llbracket v(r_l) \rrbracket.
\end{align}
Set 
\begin{align}
    a(B_y, v) : = a_{lin}(B_y,v) + a_{nl}(B_y,v), \label{eq:weak_form}  
\end{align}
and define for all $v \in K$,
\begin{align}
    F(B_y) = \mathcal{A}(B_y) + \mathcal{N}(B_y) - L,
    \qquad
    \langle F(B_y), v \rangle 
    = a(B_y,v) - L(v).
     \label{def:continuous_residual}
\end{align}
We write $F$ for both the ambient residual $S_{R,d_{\min}}\to V'$ and its
constrained restriction $U(B_y^*)\to K'$. Thus the weak form of the MRxMHD residual equation
\eqref{eq:nonlinearF} is: find $B_y\in U(B_y^*)$ such that
\begin{equation}\label{eq:residual}
    \langle F(B_y),v\rangle=0 \qquad\text{for every }v\in K.
\end{equation}

\begin{lemma}[Constrained domain and consistency]
\label{lemma:domain_consistency}
The space $K$ is closed in $V$, and $U(B_y^*)$ is relatively open in
$B_y^*+K$. If $B_y^*$ also satisfies the regional Helmholtz equations
and interface force balance, then
\[
 \langle F(B_y^*),v\rangle=0\qquad\hbox{for every }v\in K.
\]
\end{lemma}
\begin{proof}
See Appendix~\ref{app:proof-domain-consistency}.
\end{proof}

\subsection{Local continuity and linearisation}
\label{sec:residual_regularity}
The following theorem establishes the local continuity of the nonlinear form $a(B_y, v)$ defined in \eqref{eq:weak_form}. We used the trace constants $C_{tr}$ and $C_{\rm end}$
and the weighted derivative-jump estimate from Appendix~\ref{app:trace-estimates}.

\begin{theorem}  \label{thm:cont}
Consider the weak nonlinear form $a(B_y, v)$ defined in \eqref{eq:weak_form}.
For $B_y \in S_{R, d_{\min}}$ and all $v \in V$, there exists a real constant 
\[ 
    \alpha(C_{tr}, C_{\rm end}, R, d_{\min}, \mu_{\min}, \mu_{\max}, \tau_{\max}) > 0,
\] 
such that 
\begin{align}
    | a (B_y, v) | \leq \alpha \broken{B_y}_{H^2} \broken{v}_{H^2} + \frac{(1+\tau_{\max})C_{tr}}{d_{\min}}  \| \llb p\rrb \|_{l^2}\broken{v}_{H^2}
\end{align}
where 
\begin{equation}
  \|\llb p\rrb\|_{l^2}
  := \left(\sum_{l=1}^{M-1} |p_{l+1}-p_l|^2\right)^{1/2}.
\end{equation}
Moreover,
\begin{equation}
 \|\mathcal A\|_{\mathcal L(V,V')} \le C_{\mathcal A}, \qquad
 C_{\mathcal A}:=1+\mu_{\max}^2+ (1+|\epsilon|+\tau_{\max})(C_{tr}^2+C_{\rm end}^2).
 \label{ineq:bounded_A}
\end{equation}
\end{theorem} 
\begin{proof}
See Appendix~\ref{app:proof-local-continuity}.
\end{proof}

For $B_y\in S_{R,d_{\min}}$ and $w\in V$, the candidate derivative of
the interface force term \eqref{def:interf_force} is
\begin{equation}
\begin{split}
 D_w\Theta_l(B_y)={}&
 \frac{\llb\mu_l^{-2}B_y'(r_l)w'(r_l)\rrb}{\{B_y(r_l)\}} 
 -\frac{\llb p\rrb_l+\llb(2\mu_l^2)^{-1}|B_y'(r_l)|^2\rrb} {\{B_y(r_l)\}^2}\{w(r_l)\}.
 \label{eq:D_w}
\end{split}
\end{equation}
For $w,v\in V$, define
\begin{equation}
\begin{split}
 \langle D\mathcal N(B_y)[w],v\rangle:={}&
    \sum_{l=1}^{M-1}\llb w'(r_l)\rrb\{v(r_l)\} 
    + \sum_{l=1}^{M-1}D_w\Theta_l(B_y)
       \bigl(\epsilon\{v'(r_l)\}+\tau_l\llb v(r_l)\rrb\bigr),
 \label{eq:nl}
\end{split}
\end{equation}
and hence
\begin{equation}
 DF(B_y)[w]:=\mathcal A(w)+D\mathcal N(B_y)[w].
 \label{Frechet_deriv}
\end{equation}
The next two results establish boundedness of this candidate and the
Fr\'echet approximation property.

\begin{lemma}[Bounded linearised nonlinear operator]
\label{lemma:bounded_DN}
For every $B_y\in S_{R,d_{\min}}$, the operator
$D\mathcal N(B_y):V\to V'$ is bounded and linear, with
\begin{align}
 \|D_w\Theta(B_y)\|_{l^2}&\le C_{D\Theta}\broken{w}_{H^2},
 \label{ineq:main_bounded_DTheta}\\
 \|D\mathcal N(B_y)[w]\|_{V'}&\le C_{D\mathcal N}\broken{w}_{H^2},
 \label{ineq:main_bounded_DN}
\end{align}
where $D_w\Theta=(D_w\Theta_l)_{l=1}^{M-1}$ and
\begin{align*}
 C_{D\Theta}&:=\frac{C_{tr}^2R}{2d_{\min}\mu_{\min}^2}
 +\frac{C_{tr}}{d_{\min}^2}
       \left(\|\llb p\rrb\|_{l^2}
                    +\frac{C_{tr}^2R^2}{4\mu_{\min}^2}\right),\\
 C_{D\mathcal N}&:=C_{tr}^2+
                  (|\epsilon|+\tau_{\max})C_{tr}C_{D\Theta}.
\end{align*}
In particular, 
\begin{equation}
    \|DF(B_y)\|_{\mathcal L(V,V')} \le C_{\mathcal A}+C_{D\mathcal N}.
\end{equation}
\end{lemma}
\begin{proof}
See Appendix~\ref{app:proof-bounded-DN}.
\end{proof}

The above lemma establishes boundedness of the candidate derivative.
To verify the Fr\'echet approximation and control the variation of the
derivative, we work near $B_y^*$ with a uniform bound on the field norm
and a uniform positive lower bound on $|\{B_y(r_l)\}|$.
Since $B_y^*\in S_{R,d_{\min}}$ satisfies strict inequalities, continuity
of the trace maps allows us to choose this neighbourhood within the
admissible set. Accordingly, choose $\rho>0$ so that
\begin{equation}
 \broken{B_y^*}_{H^2}+\rho<R,\qquad
 C_{tr}\rho<|\{B_y^*(r_l)\}|-d_{\min},\quad l=1,\ldots,M-1.
 \label{eq:admissible_radius}
\end{equation}
Then $\overline{\operatorname{Ball}_\rho(B_y^*)}\subset S_{R,d_{\min}}$.
For perturbations at a fixed state, we also take the radius
$\widetilde\rho\le\min\{1,d_{\min}/(2C_{tr})\}$, as in the remainder
calculation in Appendix~\ref{app:proof-frechet-differentiability}.

\begin{proposition}[Fr\'echet regularity of the residual]
\label{prop:residual_regularity}
The ambient residual $F:S_{R,d_{\min}}\to V'$ is continuously
Fr\'echet differentiable, with derivative~\eqref{Frechet_deriv}.
On the above admissible ball, there are constants $C,L>0$ such that
\begin{align}
 \|F(B_y+w)-F(B_y)-DF(B_y)[w]\|_{V'}
     &\le C\broken{w}_{H^2}^2,
 \label{ineq:main_frechet_remainder}\\
 \|DF(B_1)-DF(B_2)\|_{\mathcal L(V,V')}
     &\le L\broken{B_1-B_2}_{H^2}.
 \label{ineq:main_derivative_lipschitz}
\end{align}
Here $B_y,B_y+w,B_1,B_2$ lie in
\begin{align}
    U(B^*_y) \cap \overline{\operatorname{Ball}_\rho(B_y^*)}
\end{align}
and
$\broken{w}_{H^2}<\widetilde\rho$. One may take
\[
 C=(|\epsilon|+\tau_{\max})C_{tr}C_\Theta,\qquad
 L=(1+\tau_{\max})C_{tr}C_L,
\]
where $C_\Theta$ and $C_L$ are the coefficient bounds in
\eqref{ineq:Theta_Frechet_remainder} and
\eqref{ineq:DTheta_Lipschitz}. The constrained map
$F:U(B_y^*)\to K'$ satisfies the corresponding estimates with the
same constants and directions $w\in K$.
\end{proposition}
\begin{proof}
The quadratic remainder is proved in
Appendix~\ref{app:proof-frechet-differentiability}; derivative continuity
and restriction to $K$ are proved in Appendix~\ref{app:proof-local-lipschitz}.
\end{proof}

\subsection{Regional solvability and the residual norm}
\label{sec:strong_constraint_operator}
Section~\ref{sec:residual_regularity} establishes continuity and
Fr\'echet differentiability of the constrained residual
$F:U(B_y^*)\to K'$. For stability, we seek to bound the
broken $H^2$ distance between two fields in $U(B_y^*)$ by the norm of their
residual difference. The preceding $K'$ estimates alone do not provide this
reverse bound. The regional Helmholtz inverse estimate
requires control of the volume residual in the broken $L^2$ norm. We therefore
equip the constrained residual with a norm that measures its volume component
and its interface and endpoint trace functional separately. This decomposition defines the stronger
residual space $Y\subset K'$ in which we establish the regularity of $F$.
Under the regional non-resonance condition $\Delta_l\ne0$
for every region, the volume component gives the stability bound
in Section~\ref{sec:continuous_stability}. We begin the construction of $Y$
with the regional Helmholtz operator and the space $X$ of its volume data.

For $B_y\in V$, the regional volume residual
$-B_{y,l}''-\mu_l^2B_{y,l}$ belongs to $L^2(\Omega_l)$.
We therefore collect these residual densities in the broken $L^2$ space
\[
 X:=\bigoplus_{l=1}^M L^2(\Omega_l),\qquad
 \|f\|_X^2:=\sum_{l=1}^M\|f_l\|_{L^2(\Omega_l)}^2
              =\broken{f}_{L^2}^2.
\]
Define the volume Helmholtz operator on $V$ by
\[
 \mathcal{H}:V\to X,\qquad
 \mathcal{H}(B_y)|_{\Omega_l}:=-B_{y,l}''-\mu_l^2B_{y,l}.
\]
An element $f=(f_1,\ldots,f_M)\in X$ supplies a volume forcing in
each region, with no interface matching conditions on these data.
The interface and boundary contributions to the weak residual are
represented separately below.

For regional solvability and uniqueness, we restrict $\mathcal{H}$ to
$K$, thereby imposing its two homogeneous constraints in each region. We will summarise the arguments here. Appendix~\ref{app:proof-regional-solvability} gives the details.
Substituting the cosine and sine representation of a homogeneous
Helmholtz solution into $DG_l[w]=DH_l[w]=0$ gives a $2\times2$
linear system for its coefficients $C_l,D_l$.
The coefficient matrix $\mathsf M_l$ is displayed in
Appendix~\ref{app:proof-regional-solvability}; its determinant is
$\Delta_l=\det\mathsf M_l$, where
\begin{equation}
 \Delta_l:=|\mu_l|\bigl(1-\cos(|\mu_l|h_l)\bigr)
       +\frac{R_0}{a}\frac{\mu_l}{\iota_l^-}\sin(|\mu_l|h_l),
 \qquad h_l:=r_l-r_{l-1}.
 \label{eq:constrained_determinant}
\end{equation}
The non-resonance condition $\Delta_l\ne0$ for every region ensures that
the only homogeneous solution satisfying both constraints is zero.
For a forced problem, the same matrix uniquely determines the
homogeneous correction to a particular solution.

\begin{lemma}[Regional solvability and stability]
\label{lemma:strong_isomorphism}
Assume $\Delta_l\ne0$, $l=1,\ldots,M$. For every $f\in X$ there is
a unique $w\in K$ satisfying
\[
 -w_l''-\mu_l^2w_l=f_l\quad\hbox{in }\Omega_l,\qquad l=1,\ldots,M,
\]
and
\begin{equation}
 \broken{w}_{H^2}\le C_H\|f\|_X.
 \label{ineq:regional_inverse_estimate}
\end{equation}
The constant depends on the fixed regional lengths and parameters,
including $|\Delta_l|^{-1}$. Consequently,
the restriction $\mathcal{H}|_K:K\to X$ is a bounded linear
isomorphism. The operator $\mathcal{H}:V\to X$ has nonzero regional
homogeneous solutions in its kernel; the isomorphism assertion applies
only after restriction to $K$.

Independently of the non-resonance assumption, every strong equilibrium
$B_y^*$ satisfying the essential constraints obeys
\begin{equation}
 \Delta_l B_{y,l}^*(r_l^-)=\frac{|\mu_l|\mu_l}{2\pi a}\psi_l^t.
 \label{eq:equilibrium_nonresonance}
\end{equation}
Thus nonzero regional toroidal fluxes imply the required non-resonance
at such an equilibrium.
\end{lemma}
\begin{proof}
The forced solution, constraint matrix and explicit $H^2$ estimate are
derived in Appendix~\ref{app:proof-regional-solvability}.
\end{proof}

To represent the volume residual $\mathcal{H}(B_y)$ as a functional
on $K$, define the embedding $I_X:X\to K'$ by
\[
 \langle I_X f,v\rangle:=\sum_{l=1}^M\int_{\Omega_l}f_lv_l\,\diff x,
 \quad f\in X,\quad v\in K.
\]
For $v\in K$, let
\begin{align*}
 q_l(v)&:=\epsilon\{v'(r_l)\}+\tau_l\llb v(r_l)\rrb,
                  &&l=1,\ldots,M-1,\\
 q_0(v)&:=\epsilon v'(r_0)+\tau_0v(r_0),
 &q_M(v)&:=-\epsilon v'(r_M)+\tau_Mv(r_M),
\end{align*}
and set $Q:=\operatorname{span}\{q_0,\ldots,q_M\}\subset K'$.

\begin{lemma}[Volume and trace decomposition]
\label{lemma:residual_decomposition}
For $B_y\in U(B_y^*)$,
\begin{equation}
 F(B_y)=I_X \mathcal{H}(B_y)+\mathcal{R}_{\mathrm{tr}}(B_y),
 \label{eq:residual_density_trace_split}
\end{equation}
where $\mathcal{R}_{\mathrm{tr}}:U(B_y^*)\to Q$ is the trace residual,
collecting the interface and endpoint contributions:
\begin{align*}
 \mathcal{R}_{\mathrm{tr}}(B_y)={}&\sum_{l=1}^{M-1}
       \bigl(\llb B_y(r_l)\rrb+\Theta_l(B_y)\bigr)q_l\\
 &+\bigl(B_y(r_0)-B_y^*(r_0)\bigr)q_0
       +\bigl(B_y(r_M)-B_y^*(r_M)\bigr)q_M.
\end{align*}
The map $I_X:X\to K'$ is injective and $I_X(X)\cap Q=\{0\}$. Hence
\begin{equation}
 Y:=I_X(X)\oplus Q,\qquad
 \|I_X f+q\|_Y^2:=\|f\|_X^2+\|q\|_{K'}^2
 \label{def:strong_residual_norm}
\end{equation}
defines a Banach space continuously embedded in $K'$, with
\begin{equation}
 \|I_X f+q\|_{K'}\le\sqrt{2}\|I_X f+q\|_Y,
 \qquad \|f\|_X\le\|I_X f+q\|_Y.
 \label{ineq:residual_projection_bound}
\end{equation}
\end{lemma}
\begin{proof}
See Appendix~\ref{app:proof-residual-decomposition}.
\end{proof}
The norm measures the $L^2$ volume density and the combined trace
functional. No independence of the functionals $q_l$ is required.

\begin{proposition}[Regularity in the stronger residual norm]
\label{prop:strong_residual_regularity}
The constrained residual $F:U(B_y^*)\to Y$ is continuously Fr\'echet
differentiable. On each admissible ball from
Proposition~\ref{prop:residual_regularity}, its remainder and derivative
satisfy
\begin{align}
 \|F(B_y+w)-F(B_y)-DF(B_y)[w]\|_Y
     &\le C\broken{w}_{H^2}^2,
 \label{eq:strong_residual_remainder}\\
 \|DF(B_1)-DF(B_2)\|_{\mathcal L(K,Y)}
     &\le L\broken{B_1-B_2}_{H^2},
 \label{eq:strong_residual_derivative_lipschitz}
\end{align}
with the same $C,L$ and perturbation conditions, and with $w\in K$.
\end{proposition}
\begin{proof}
See Appendix~\ref{app:proof-strong-residual-regularity}.
\end{proof}

\subsection{Continuous residual stability and uniqueness}
\label{sec:continuous_stability}
The main estimate combines consistency
(Lemma~\ref{lemma:domain_consistency}), regional solvability
(Lemma~\ref{lemma:strong_isomorphism}), and the volume projection bound
(Lemma~\ref{lemma:residual_decomposition}).
Propositions~\ref{prop:residual_regularity} and
\ref{prop:strong_residual_regularity} establish the accompanying
differentiability and derivative bounds.

\begin{theorem}[Continuous residual stability and uniqueness]
\label{thm:continuous_residual_stability}
Let $B_y^*\in S_{R,d_{\min}}$ be a strong equilibrium satisfying the
prescribed essential constraints and endpoint data. Assume
$\Delta_l\ne0$ for $l=1,\ldots,M$. Then, for all
$B_{y,1},B_{y,2}\in U(B_y^*)$,
\begin{equation}
 \broken{B_{y,1}-B_{y,2}}_{H^2}
 \le C_H\|F(B_{y,1})-F(B_{y,2})\|_Y.
 \label{eq:continuous_residual_stability}
\end{equation}
In particular, $F$ is injective on $U(B_y^*)$, $B_y^*$ is its unique
zero there, and
\begin{equation}
 \broken{B_y-B_y^*}_{H^2}\le C_H\|F(B_y)\|_Y,
 \qquad B_y\in U(B_y^*).
 \label{eq:continuous_residual_error}
\end{equation}
\end{theorem}
\begin{proof}
Let $w=B_{y,1}-B_{y,2}$. The affine constraints imply
$DG_l[w]=DH_l[w]=0$, hence $w\in K$. Applying
\eqref{ineq:regional_inverse_estimate} and
\eqref{ineq:residual_projection_bound} gives
\begin{align*}
 \broken{w}_{H^2}
 &\le C_H\|\mathcal{H}w\|_X
   =C_H\|\mathcal{H}(B_{y,1})-\mathcal{H}(B_{y,2})\|_X\\
 &\le C_H\|F(B_{y,1})-F(B_{y,2})\|_Y.
\end{align*}
Taking $B_{y,2}=B_y^*$ and using
Lemma~\ref{lemma:domain_consistency} proves the error bound and uniqueness.
\end{proof}
This theorem assumes an existing admissible strong equilibrium. It
controls errors between fields satisfying the same essential constraints;
it does not assert existence for arbitrary prescribed physical data.
The constants concern a fixed regional configuration and may deteriorate
as a regional determinant approaches zero.

\begin{remark}[Compatibility of prescribed data]
\label{rem:fixed_data_compatibility}
Under regional non-resonance, the fixed interface positions and prescribed
$\mu_l$, $\psi_l^t$ and $\iota_l^-$ uniquely determine the regional
Helmholtz fields satisfying the essential constraints. Their magnetic
pressures $|\bm B_l|^2/2$ are constant within each plasma region.
Consequently, force balance requires the prescribed pressure jumps to satisfy
\[
 \llb p+\tfrac12|\bm B|^2\rrb_l=0,
 \qquad l=1,\ldots,M-1.
\]
Prescribed endpoint values must also agree with these fields, and
plasma--vacuum force balance requires
$p_M+\tfrac12|\bm B_M|^2=p^{\mathcal V}+\tfrac12|\bm B^{\mathcal V}|^2$.
Independent choices of all these data therefore need not admit an
equilibrium.
\end{remark}

The $Y$-norm defined in Lemma~\ref{lemma:residual_decomposition}
measures both the regional Helmholtz residual and the trace functional. In this norm the constrained residual has a locally Lipschitz Fr\'echet derivative (Proposition~\ref{prop:strong_residual_regularity}).
Under the regional non-resonance condition $\Delta_l\ne0$,
Theorem~\ref{thm:continuous_residual_stability} bounds the broken
$H^2$ distance between any two fields in $U(B_y^*)$ by the
$Y$-norm of their MRxMHD residual difference. The proof uses
the regional inverse estimate for the volume component. Thus an admissible
strong equilibrium $B_y^*$ is the unique zero of $F$ in this class.

\section{The DG method and nonlinear algorithm}
\label{sec:The DG Method and Analysis}
The continuous weak form \eqref{eq:weak_form} naturally extends to an interior-penalty DG (IPDG) discretisation on a mesh fitted to the plasma interfaces, using Gauss–Lobatto–Legendre nodes within each element. At each residual evaluation, we reconstruct the interface data from the trial field and the prescribed physical constraints. 

\subsection{Discrete spaces and the DG residual}
\label{subsec:discrete_constrained_residual}

Let $\mathcal T_h=\{E_n=(x_{n-1},x_n)\}_{n=1}^{N}$ be a mesh of $\Omega=\cup_{l=1}^{M}\Omega_l$ such that every plasma interface is a mesh node, $r_l=x_{n_l}$. We set $h_E:=|E|$, $h:=\max_{E\in\mathcal T_h}h_E$, and $\mathcal T_h^l:=\{E\in\mathcal T_h:E\subset\Omega_l\}$.
For polynomial degree $k\geq 1$, we define the discrete space by
\begin{align}
    V_h
    :=\left\{v_h\in L^2(\Omega):
        v_h|_E\in\mathbb P_k(E)
        \quad\text{for every }E\in\mathcal T_h
      \right\}.
\label{def:discrete_space}
\end{align}
At every interior mesh node, the two traces are independent and
\begin{equation}
 \llb v_h(x_n)\rrb=v_h(x_n^+)-v_h(x_n^-),\qquad
 \{v_h(x_n)\}=\tfrac12\bigl(v_h(x_n^+)+v_h(x_n^-)\bigr).
\end{equation}
We use $\epsilon=1$ and choose the penalties
\begin{equation}
 \tau_n=\max\!\left(\frac{\sigma}{h_{E_n}},
                         \frac{\sigma}{h_{E_{n+1}}}\right),\quad
 \tau_0=\frac{\sigma_0}{h_{E_1}},\quad
 \tau_N=\frac{\sigma_N}{h_{E_N}},
 \label{eq:dg_penalties}
\end{equation}
where $n=1,\ldots,N-1$, $\sigma>k^2$, and $\sigma_0,\sigma_N>2k^2$ \cite{Epshteyn_SIPGpenalty_07}.

The linear Helmholtz form is
\begin{equation}
\begin{split}
 a_{h,\mathrm{lin}}(B_{y,h},v_h)
 ={}&\sum_{l=1}^M\sum_{E\in\mathcal T_h^l}
       \int_E(B_{y,h}'v_h'-\mu_l^2B_{y,h}v_h)\,\diff x\\
 &+\sum_{n=1}^{N-1}\left(
       \{B_{y,h}'(x_n)\}\llb v_h(x_n)\rrb
       +\epsilon\llb B_{y,h}(x_n)\rrb\{v_h'(x_n)\}\right)\\
 &+\sum_{n=1}^{N-1}\tau_n
       \llb B_{y,h}(x_n)\rrb\llb v_h(x_n)\rrb\\
 &+B_{y,h}'(x_0)v_h(x_0)-B_{y,h}'(x_N)v_h(x_N)\\
 &+\epsilon B_{y,h}(x_0)v_h'(x_0)
       -\epsilon B_{y,h}(x_N)v_h'(x_N)\\
 &+\tau_0B_{y,h}(x_0)v_h(x_0)
       +\tau_NB_{y,h}(x_N)v_h(x_N).
 \label{def:discrete_linear_form}
\end{split}
\end{equation}
At each physical plasma interface $r_l$, define
\begin{equation}
 \Theta_{l,h}(B_{y,h})
 =\frac{\llb p\rrb_l+
        \llb (2\mu^2)^{-1}|B_{y,h}'(r_l)|^2\rrb}
       {\{B_{y,h}(r_l)\}},\qquad l=1,\ldots,M-1,
 \label{def:discrete_theta}
\end{equation}
with nonzero interface averages and $\mu_l\ne0$ in each plasma
region. The nonlinear interface form is
\begin{equation}
\begin{split}
 a_{h,\mathrm{nl}}(B_{y,h},v_h)
 =\sum_{l=1}^{M-1}
 \Bigl[ &\llb B_{y,h}'(r_l)\rrb\{v_h(r_l)\} 
       +\Theta_{l,h}(B_{y,h}) \bigl(\epsilon\{v_h'(r_l)\}
       +\tau_{n_l}\llb v_h(r_l)\rrb\bigr)\Bigr].
 \label{def:discrete_nonlinear_form}
\end{split}
\end{equation}
For endpoint data $g_0,g_N$, the Nitsche load is
\begin{equation}
 L_h(v_h)=g_0\bigl(\epsilon v_h'(x_0)+\tau_0v_h(x_0)\bigr)
          +g_N\bigl(-\epsilon v_h'(x_N)+\tau_Nv_h(x_N)\bigr).
 \label{eq:dg_endpoint_load}
\end{equation}
Thus $a_h=a_{h,\mathrm{lin}}+a_{h,\mathrm{nl}}$ gives the weak residual
\begin{equation}
 \langle F_h(B_{y,h}),v_h\rangle
 =a_h(B_{y,h},v_h)-L_h(v_h),\qquad v_h\in V_h.
 \label{def:discrete_residual}
\end{equation}

\subsection{DG operators and nodal representation}
\label{subsec:dgsem_operators}

In Sections~3.2--3.3 we suppress $h$ on the discrete fields and
interface coefficients. On $E\subset\Omega_l$, use the affine map
$T_E(\xi)=x_{n-1}+h_E(1+\xi)/2$ from $[-1,1]$ and the degree-$k$
GLL interpolant
$(B_y\circ T_E)(\xi)=\sum_{j=0}^k B_{y,j}\ell_j(\xi)$.
The GLL nodes $\xi_i$, weights $w_i$, and basis
$\ell_j(\xi_i)=\delta_{ij}$ define \cite{kopriva_09}
\begin{equation}
 \widehat W=\operatorname{diag}(w_0,\ldots,w_k),\qquad
 \widehat D_{ij}=\ell_j'(\xi_i),\qquad
 M_E=\frac{h_E}{2}\widehat W,\qquad
 D_E=\frac{2}{h_E}\widehat D.
 \label{eq:dgsem_element_operators}
\end{equation}
The local Helmholtz matrix is
\begin{equation}
 K_E=D_E^TM_ED_E-\mu_l^2M_E
 =\frac{2}{h_E}\widehat D^T\widehat W\widehat D
   -\mu_l^2\frac{h_E}{2}\widehat W.
 \label{eq:dgsem_element_entries}
\end{equation}
The GLL rule integrates the stiffness term exactly and approximates
the mass term. The same weights give the regional fluxes 
\begin{equation}
 \psi_{l,h}^p=2\pi R_0\sum_{E\in\mathcal T_h^l}
                   \mathbf1^TM_E\mathbf B_{y,E},\qquad
 \psi_{l,h}^t=2\pi a\sum_{E\in\mathcal T_h^l}
                   \mathbf1^TM_E\mathbf B_{z,E}.
 \label{eq:dgsem_flux_sum}
\end{equation}
The broken $L^2$ norm is defined as:
\begin{equation}
 \broken{v}_{L^2}^2:=\sum_{E\in\mathcal T_h}\int_E|v|^2\,\diff x
 \approx\sum_{E\in\mathcal T_h}\mathbf v_E^TM_E\mathbf v_E.
 \label{eq:dgsem_l2_norm}
\end{equation}

Let $e_L=(1,0,\ldots,0)^T$ and $e_R=(0,\ldots,0,1)^T$.
The endpoint operators on $E$ are
\begin{equation}
 \begin{aligned}
 B_y(x_{n-1}^+)&=e_L^T\mathbf B_{y,E},
 &B_y(x_n^-)&=e_R^T\mathbf B_{y,E},\\
 B_y'(x_{n-1}^+)&=e_L^TD_E\mathbf B_{y,E},
 &B_y'(x_n^-)&=e_R^TD_E\mathbf B_{y,E}.
 \end{aligned}
 \label{eq:dgsem_trace_vectors}
\end{equation}
At an interior node $x_n$, let $E^-,E^+$ be the adjacent elements. The interior coupling is
\begin{equation}
 \begin{aligned}
  \{B_y'(x_n)\}\llb v(x_n)\rrb
   +\epsilon\llb B_y(x_n)\rrb\{v'(x_n)\}
   +\tau_n\llb B_y(x_n)\rrb\llb v(x_n)\rrb
 = \begin{bmatrix}(\mathbf v^-)^T&(\mathbf v^+)^T\end{bmatrix}
 \begin{bmatrix}C_{11}&C_{12}\\C_{21}&C_{22}\end{bmatrix}
 \begin{bmatrix}\mathbf B_y^-\\\mathbf B_y^+\end{bmatrix}
 \end{aligned}
 \label{eq:dgsem_face_form}
\end{equation}
where
\begin{equation}
 \begin{aligned}
 C_{11}
 &=-\frac{1}{h_{E^-}}e_Re_R^T\widehat D
   -\frac{\epsilon}{h_{E^-}}\widehat D^Te_Re_R^T
   +\tau_ne_Re_R^T,\\
 C_{12}
 &=-\frac{1}{h_{E^+}}e_Re_L^T\widehat D
   +\frac{\epsilon}{h_{E^-}}\widehat D^Te_Re_L^T
   -\tau_ne_Re_L^T,\\
 C_{21}
 &=\frac{1}{h_{E^-}}e_Le_R^T\widehat D
   -\frac{\epsilon}{h_{E^+}}\widehat D^Te_Le_R^T
   -\tau_ne_Le_R^T,\\
 C_{22}
 &=\frac{1}{h_{E^+}}e_Le_L^T\widehat D
   +\frac{\epsilon}{h_{E^+}}\widehat D^Te_Le_L^T
   +\tau_ne_Le_L^T.
 \end{aligned}
 \label{eq:dgsem_coupling_blocks}
\end{equation}

At a plasma interface $r_l=x_{n_l}$, the nonlinear form contributes
\begin{equation}
 \begin{aligned}
 \mathbf N_l^-
 &=\tfrac12\llb B_y'(r_l)\rrb e_R
   +\left(\frac{\epsilon}{h_{E^-}}\widehat D^Te_R
           -\tau_{n_l}e_R\right)\Theta_l(B_y),\\
 \mathbf N_l^+
 &=\tfrac12\llb B_y'(r_l)\rrb e_L
   +\left(\frac{\epsilon}{h_{E^+}}\widehat D^Te_L
           +\tau_{n_l}e_L\right)\Theta_l(B_y).
 \end{aligned}
 \label{eq:dgsem_nonlinear_loads}
\end{equation}
The endpoint residuals are
\begin{equation}
 \begin{aligned}
 \mathbf r_0
 &=e_Le_L^TD_{E_1}\mathbf B_{y,1}
   +\bigl(\epsilon D_{E_1}^Te_L+\tau_0e_L\bigr)
       \bigl(e_L^T\mathbf B_{y,1}-g_0\bigr),\\
 \mathbf r_N
 &=-e_Re_R^TD_{E_N}\mathbf B_{y,N}
   +\bigl(-\epsilon D_{E_N}^Te_R+\tau_Ne_R\bigr)
       \bigl(e_R^T\mathbf B_{y,N}-g_N\bigr),
 \end{aligned}
 \label{eq:dgsem_boundary_residuals}
\end{equation}
with local right-hand sides
\begin{equation}
 \mathbf b_0=g_0\bigl(\epsilon D_{E_1}^Te_L+\tau_0e_L\bigr),\qquad
 \mathbf b_N=g_N\bigl(-\epsilon D_{E_N}^Te_R+\tau_Ne_R\bigr).
 \label{eq:dgsem_boundary_loads}
\end{equation}

Assemble $K_E$, the four coupling blocks, and the homogeneous endpoint terms into $A$;
embed $\mathbf N_l^\pm$ and $\mathbf b_0,\mathbf b_N$ in their element
blocks to obtain $\mathbf N(\mathbf B_y)$ and $\mathbf b(g_0,g_N)$.
The nodal representation of the nonlinear form and its load is
\begin{equation}
 a_h(B_y,v)\approx
 \mathbf v^T\bigl(A\mathbf B_y+\mathbf N(\mathbf B_y)\bigr),\qquad
 L_h(v)=\mathbf v^T\mathbf b(g_0,g_N).
 \label{eq:dgsem_nonlinear_form}
\end{equation}
Consequently, the assembled residual and equivalent right-hand side are
\begin{equation}
 \begin{aligned}
 \langle F_h(B_y),v\rangle
 &\approx\mathbf v^T\bigl(A\mathbf B_y+\mathbf N(\mathbf B_y)
                            -\mathbf b(g_0,g_N)\bigr),\\
 A\mathbf B_y&=\mathbf b(g_0,g_N)-\mathbf N(\mathbf B_y).
 \end{aligned}
 \label{eq:dgsem_assembled_residual}
\end{equation}
Section~\ref{sec:non-linear solver} specifies the reconstructed
coefficients used in $\mathbf N$ and the state-dependent value of $g_0$
for the implemented nonlinear system.

\subsection{Nonlinear solution algorithm}
\label{sec:non-linear solver}

The nonlinear solve uses $A$ and the interface and boundary operators
of Section~\ref{subsec:dgsem_operators}. These are assembled once for
fixed geometry, regional parameters, and discretisation.
At each residual evaluation, the regional flux and rotational-transform
relations determine the interface coefficients and the left endpoint
value from the current trial field $B_y$.

At each plasma interface $r_l$, $l=1,\ldots,M-1$, reconstruct
\begin{equation}
 \begin{aligned}
 \widehat B_y(r_l^-)&=B_y(r_l^-),\\
 \widehat B_y(r_l^+)&=B_y(r_{l+1}^-)
          -\frac{\mu_{l+1}}{2\pi a}\psi_{l+1}^t,\\
 \widehat B_z(r_l^-)&=\frac{R_0}{a\iota_l^-}B_y(r_l^-),\\
 \widehat B_z(r_l^+)&=\frac{R_0}{a\iota_{l+1}^-}B_y(r_{l+1}^-)
          +\frac{\mu_{l+1}}{2\pi R_0}\psi_{l+1,h}^p.
 \end{aligned}
 \label{eq:dgsem_reconstructed_traces}
\end{equation}
Hats on fields denote reconstructed interface values. The toroidal
flux $\psi_{l+1}^t$ is prescribed, whereas $\psi_{l+1,h}^p$ is
recomputed from the trial field using \eqref{eq:dgsem_flux_sum}.
The nonlinear coefficient is
\begin{equation}
 \widehat\Theta_l
 =\frac{\llb p\rrb_l+\tfrac12\llb\widehat B_z(r_l)^2\rrb}
       {\{\widehat B_y(r_l)\}},
 \label{eq:dgsem_reconstructed_scalars}
\end{equation}
which requires $\{\widehat B_y(r_l)\}\ne0$. Jumps and averages use
the two reconstructed values at the same interface.
In \eqref{eq:dgsem_nonlinear_loads}, substitute
$\llb\mu\widehat B_z(r_l)\rrb$ for $\llb B_y'(r_l)\rrb$ and
$\widehat\Theta_l$ for $\Theta_l(B_y)$ to obtain
$\widehat{\mathbf N}_l^\pm$.

We enclose the plasma regions with a vacuum region
$\mathcal V=(r_M,r_{\mathrm{wall}})$, bounded externally by the
perfectly conducting wall. The DG mesh extends through $\mathcal V$,
where $\mu_{\mathcal V}=0$. The endpoint data in
\eqref{eq:dgsem_boundary_loads} are
\begin{equation}
 g_0(\mathbf B_y)=B_y(r_1^-)-\frac{\mu_1}{2\pi a}\psi_1^t,
 \qquad
 g_N=\frac{\psi_{\mathcal V}^p}
              {2\pi R_0(r_{\mathrm{wall}}-r_M)}.
 \label{eq:dgsem_solver_boundary_data}
\end{equation}
Here $N$ refers to the last element of the extended mesh. At the
plasma--vacuum interface, the reconstructed vacuum values use the
current trial wall trace:
\begin{equation}
 \widehat B_y(r_M^+)=B_y(r_{\mathrm{wall}}),\qquad
 \widehat B_z(r_M^+)=\frac{R_0}{a\iota_{\mathcal V}}B_y(r_{\mathrm{wall}}),
 \label{eq:dgsem_vacuum_traces}
\end{equation}
where $\iota_{\mathcal V}=\psi_{\mathcal V}^p/\psi_{\mathcal V}^t$.
The plasma-side values at $r_M$ follow the first and third relations
in \eqref{eq:dgsem_reconstructed_traces}. These traces give
$\widehat\Theta_M$ and $\widehat{\mathbf N}_M^\pm$ by the same
formulas, without dividing by $\mu_{\mathcal V}$.

Assembling the reconstructed interface vectors gives
$\widehat{\mathbf N}(\mathbf B_y)$. The full nodal system is
\begin{equation}
 \mathbf F(\mathbf B_y)
 =A\mathbf B_y+\widehat{\mathbf N}(\mathbf B_y)
       -\mathbf b\bigl(g_0(\mathbf B_y),g_N\bigr)=\mathbf0.
 \label{eq:dgsem_algebraic_residual}
\end{equation}
We solve \eqref{eq:dgsem_algebraic_residual} in JAX~\cite{jax2018github} using the
trust-region dogleg method in \texttt{Optimistix}~\cite{rader_optimistix_2024}.

After convergence, regional Helmholtz solves recover $B_z$ from the
solved $B_y$ traces and rotational-transform data. In the vacuum,
$B_z$ is the constant $R_0B_y(r_{\mathrm{wall}})/(a\iota_{\mathcal V})$.
The next section examines the convergence of the magnetic-field components and the force balance error.

\section{Numerical experiments and convergence tests}
\label{sec:numerical_experiments}
We perform numerical experiments to verify the theory and numerical methods derived in this paper.
As a reference, we will construct an exact MRxMHD family of profiles from a smooth
ideal-MHD equilibrium. We first show the numerical convergence
of the DG method for a fixed MRxMHD profile. We then increase the number of plasma volumes to demonstrate the convergence of the MRxMHD profiles to the ideal-MHD equilibrium. Throughout this section,
$\mu_0=1$, and the plasma and vacuum intervals are
$\Omega=(0,1)$ and $\mathcal V=(1,1.5)$.
The exact MRxMHD field is $\bm B$, its numerical approximation is
$\bm B_h$, and the ideal reference is $\bm B^{\mathrm{ideal}}$.

\subsection{Ideal MHD equilibrium}
\label{subsec:ideal_equilibrium}

In the slab geometry, the force balance $\grad p = \bm{J} \cross \bm{B}$ of ideal MHD  requires the total pressure $p+|\bm B|^2/2$ to be constant. We construct a smooth reference
by prescribing the magnetic-field amplitude and phase as
\begin{equation}
 b(x)=1+\frac{x}{2},\qquad
 \theta(x)=\theta_0+\ln\left(1+\frac{x}{2}\right),
 \label{eq:ideal_amplitude_phase}
\end{equation}
where $\theta_0$ is the field angle at $x=0$. With constant total
pressure $p_{\mathrm{total}}$, the ideal-MHD equilibrium is then
\begin{equation}
 \bm B^{\mathrm{ideal}}(x)
 =\bigl(0,b(x)\sin\theta(x),b(x)\cos\theta(x)\bigr),\qquad
 p^{\mathrm{ideal}}(x)
 =p_{\mathrm{total}}-\frac{b(x)^2}{2}.
 \label{eq:ideal_reference_equilibrium}
\end{equation}
The field is divergence-free, and its current separates into
parallel and perpendicular components:
\begin{align}
 \bm J^{\mathrm{ideal}}
 &=\nabla\times\bm B^{\mathrm{ideal}}
 =\theta'(x)\bm B^{\mathrm{ideal}}
   +b'(x)\bigl(0,-\cos\theta(x),\sin\theta(x)\bigr)
   \nonumber\\
 &=\bm J^{\mathrm{ideal}}_{\parallel}
   +\bm J^{\mathrm{ideal}}_{\perp}.
 \label{eq:ideal_current}
\end{align}
The perpendicular component supports the pressure gradient,
\begin{equation}
 \nabla p^{\mathrm{ideal}}
 =\bm J^{\mathrm{ideal}}\times\bm B^{\mathrm{ideal}}
 =-b(x)b'(x)\,\bm e_x.
 \label{eq:ideal_force_balance}
\end{equation}
The parallel-current coefficient is
\begin{equation}
 \mu^{\mathrm{ideal}}(x)
 :=\frac{\bm J^{\mathrm{ideal}}\cdot\bm B^{\mathrm{ideal}}}
          {|\bm B^{\mathrm{ideal}}|^2}
 =\theta'(x)=\frac{1}{2+x}.
 \label{eq:mu_ideal}
\end{equation}
Hence the ideal parallel current has constant magnitude
$\mu^{\mathrm{ideal}}(x)b(x)=1/2$. This property and the phase
$\theta$ determine the MRxMHD profiles constructed below. The
rotational transform is
\begin{equation}
 \iota^{\mathrm{ideal}}(x)
 =\frac{R_0}{a}
  \frac{B_y^{\mathrm{ideal}}(x)}{B_z^{\mathrm{ideal}}(x)}
 =\frac{R_0}{a}\tan\theta(x).
 \label{eq:iota_ideal}
\end{equation}

All experiments use
\[
 \theta_0=\frac{\pi}{6},\qquad
 p_{\mathrm{total}}=\frac98,\qquad
 \frac{R_0}{a}=2.
\]
We complete the equilibrium with the constant vacuum field
\begin{equation}
 \bm B^{\mathcal V}
 =\sqrt{2p_{\mathrm{total}}}\,
  \bigl(0,\sin\theta(1),\cos\theta(1)\bigr),\qquad
 p^{\mathcal V}=0.
 \label{eq:ideal_vacuum}
\end{equation}
This field matches the total pressure and field direction at the
plasma-vacuum interface $x=1$. Since $p_{\mathrm{total}}=b(1)^2/2$, we also have
$p^{\mathrm{ideal}}(1)=0$ and
$\bm B^{\mathcal V}=\bm B^{\mathrm{ideal}}(1)$.

\subsection{Construction of the MRxMHD profiles}
\label{subsec:manufactured_equilibria}
Choose a plasma partition $0=r_0<r_1<\cdots<r_M=1$, with
regions $\Omega_l=(r_{l-1},r_l)$ and widths $h_l=r_l-r_{l-1}$.
These regions define the plasma volumes; the DG mesh $\mathcal T_h$
subdivides them for the numerical approximation.

Within each region, the Beltrami equation requires a constant field
amplitude and a phase with constant slope $\mu_l$. To preserve
the ideal phase change across the region, choose
\begin{equation}
 \mu_l=\frac{1}{h_l}\int_{r_{l-1}}^{r_l}
       \mu^{\mathrm{ideal}}(x)\,\mathrm dx
       =\frac{1}{h_l}\ln\frac{2+r_l}{2+r_{l-1}}.
 \label{eq:manufactured_mu_average}
\end{equation}
We fix the phase at the left endpoint to its ideal value and choose
the amplitude to preserve the ideal parallel-current magnitude:
\begin{equation}
 \theta_l(x)=\theta(r_{l-1})+\mu_l(x-r_{l-1}),\qquad
 b_l=\frac{1}{2\mu_l}.
 \label{eq:manufactured_amplitude_phase}
\end{equation}
Since $\mu_lh_l=\theta(r_l)-\theta(r_{l-1})$, the regional phase
matches the ideal phase at both endpoints. The normalisation
$\mu_lb_l=1/2$ selects the manufactured family used here.

The magnetic field is now determined, and the pressure follows
by imposing the same total pressure in every region:
\begin{equation}
 \bm B_l(x)
 =\bigl(0,b_l\sin\theta_l(x),b_l\cos\theta_l(x)\bigr),\qquad
 p_l=p_{\mathrm{total}}-\frac{b_l^2}{2}.
 \label{eq:manufactured_mr_family}
\end{equation}
Thus $\nabla\times\bm B_l=\mu_l\bm B_l$ and $p_l$ is constant
within each region. Across plasma interfaces, the
pressure jumps are
\begin{equation}
 \llb p\rrb_l=-\frac12\bigl(b_{l+1}^2-b_l^2\bigr),
 \qquad l=1,\ldots,M-1,
 \label{eq:manufactured_pressure_jumps}
\end{equation}
such that the force balance condition \eqref{eq:interface_force} holds. For every plasma partition, the vacuum field
\eqref{eq:ideal_vacuum} matches the phase at $r_M=1$ and has total
pressure $p_{\mathrm{total}}$. The same vacuum field therefore satisfies
force balance at the plasma--vacuum interface for all profiles, with
$\llb p\rrb_M=-p_M$.
Phase matching and $\mu_lb_l=1/2$ also give
$\bm J_l(r_l^-)=\bm J_{l+1}(r_l^+)$ at internal plasma
interfaces. These one-sided volume currents agree, while the
magnetic-amplitude jumps support surface currents.

The data for the fixed-interface state problem follow from these
fields. In each plasma region, the exact fluxes are
\begin{align}
 \frac{\psi_l^t}{2\pi a}
 &=\int_{r_{l-1}}^{r_l}B_{z,l}\,\mathrm dx
 =\frac{b_l}{\mu_l}
   \bigl[\sin\theta(r_l)-\sin\theta(r_{l-1})\bigr],
 \label{eq:manufactured_toroidal_flux}\\
 \frac{\psi_l^p}{2\pi R_0}
 &=\int_{r_{l-1}}^{r_l}B_{y,l}\,\mathrm dx
 =\frac{b_l}{\mu_l}
   \bigl[\cos\theta(r_{l-1})-\cos\theta(r_l)\bigr],
 \label{eq:manufactured_poloidal_flux}
\end{align}
and the inner-side rotational transforms are
$\iota_l^-=(R_0/a)\tan\theta(r_l)$. We prescribe $\mu_l$,
$\psi_l^t$, $\iota_l^-$ and the pressure jumps, together with
the vacuum fluxes obtained by integrating \eqref{eq:ideal_vacuum}
over $\mathcal V$. In the nonlinear residual, the plasma poloidal
fluxes are reconstructed from the trial field $B_y$;
\eqref{eq:manufactured_poloidal_flux} gives their exact values.

This construction supplies compatible prescribed data
and explicit strong equilibria. When the admissibility and regional
non-resonance assumptions hold,
Theorem~\ref{thm:continuous_residual_stability} establishes their uniqueness
within the corresponding constrained admissible set.

\begin{figure}[H]
 \centering
 \includegraphics[width=\textwidth]{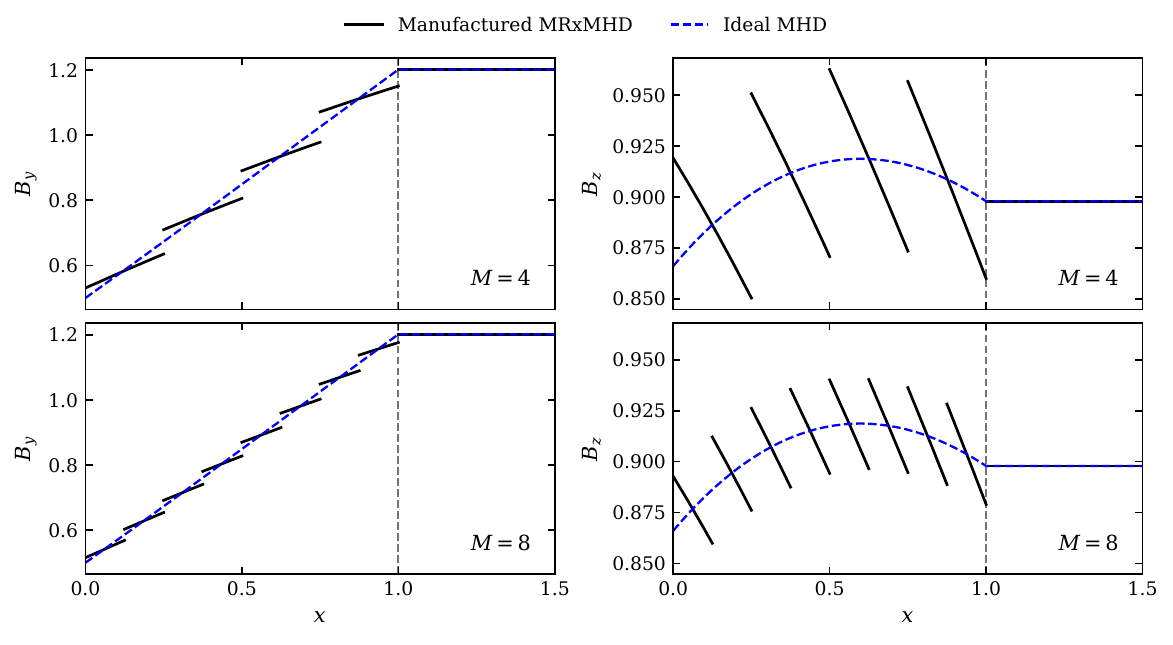}
 \caption{Exact MRxMHD fields (solid black curves) and the ideal-MHD
 reference (dashed blue curves) for $M=4$ and $M=8$ uniformly
 spaced plasma volumes (rows), with $B_y$ and $B_z$ in the two
 columns. The plasma occupies $[0,1]$ and the vacuum $[1,1.5]$.}
 \label{fig:manufactured_comparison}
\end{figure}

\begin{figure}[H]
 \centering
 \includegraphics[width=\textwidth]{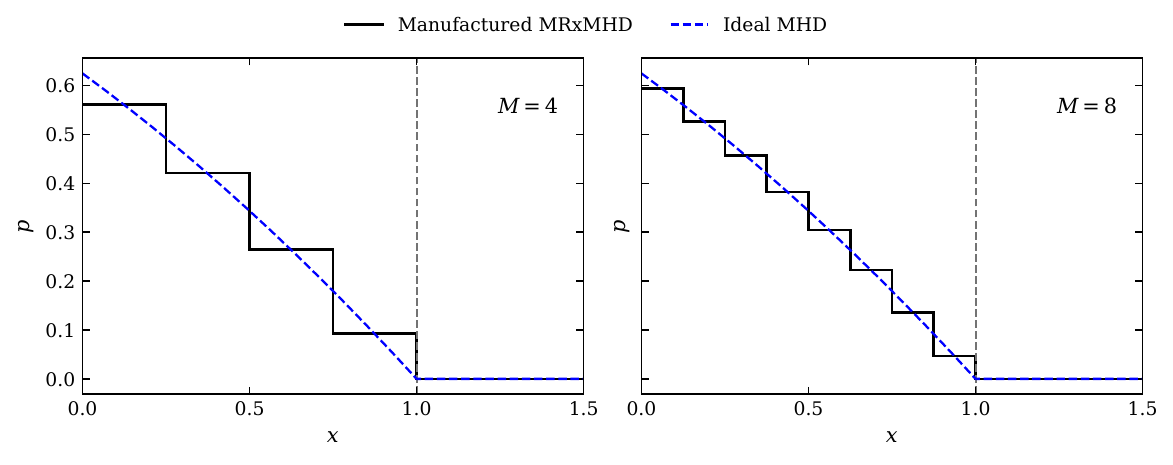}
 \caption{Analytic MRxMHD pressure (black steps) and ideal-MHD pressure
 (dashed blue curve) for $M=4$ (left) and $M=8$ (right), including
 the vacuum on $[1,1.5]$. The regional pressures satisfy
 $p_l+b_l^2/2=p_{\mathrm{total}}$ and approach the smooth ideal
 profile as the plasma partition is refined.}
 \label{fig:manufactured_pressure_comparison}
\end{figure}

The experiments below use uniform plasma interfaces $r_l=l/M$.
As $M$ changes, $\mu_lb_l=1/2$ and
$p_l+b_l^2/2=p_{\mathrm{total}}$ remain fixed, while the regional
amplitudes and pressures, including those in the first region, vary.
Figures~\ref{fig:manufactured_comparison}
and~\ref{fig:manufactured_pressure_comparison} compare the resulting
fields and stepped pressures with the ideal reference for $M=4$
and $M=8$. Increasing $M$ reduces the jumps and brings the
MRxMHD profiles closer to the smooth reference.

\subsection{Numerical convergence}
\label{subsec:convergence_study}
\begin{figure}[H]
 \centering
 \includegraphics[width=\textwidth]{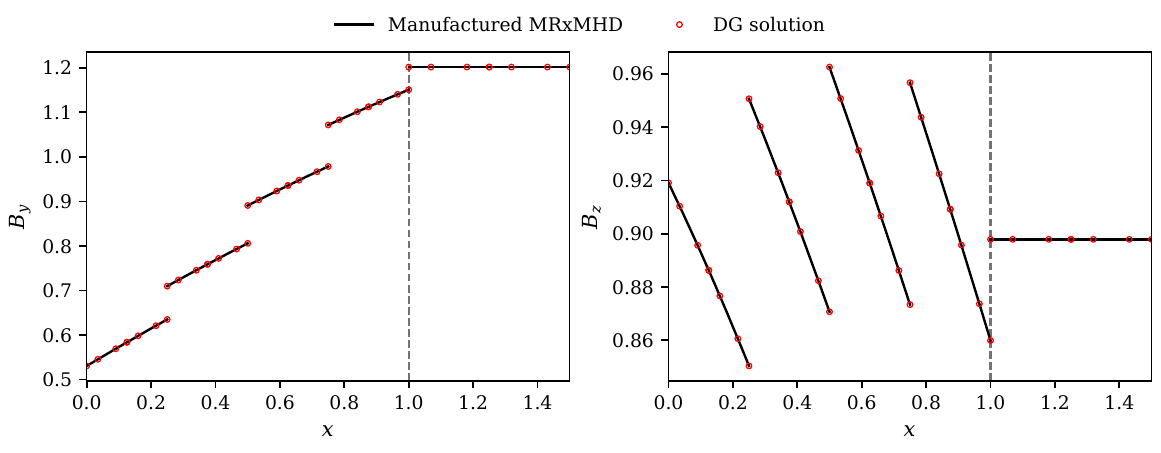}
 \caption{Numerical $B_{y,h}$ (left) and $B_{z,h}$ (right), shown as red
 markers, compared with the exact regional fields (black curves) for
 $M=4$, $k=3$, $N_E=2$, and $N_{\mathrm{dof}}=40$.
 The plasma occupies $[0,1]$ and the vacuum $[1,1.5]$.
 The dashed grey vertical line marks the
plasma--vacuum interface at $x=1$.}
\label{fig:profile18_solution}
\end{figure}

We first assess the DG discretisation for a fixed MRxMHD equilibrium
with $M=4$ plasma volumes and $r_l=l/4$. Let $N_E$ denote the number
of uniform DG elements in each plasma region and in the vacuum. The number
of scalar degrees of freedom is then
$N_{\mathrm{dof}}=(M+1)N_E(k+1)$.
Figure~\ref{fig:profile18_solution} compares the numerical and exact
regional fields for $k=3$ and $N_E=2$, giving
$N_{\mathrm{dof}}=40$ including the vacuum. The numerical solution
resolves the regional fields and their jumps at the plasma interfaces.

To study convergence, we take $k=1,\ldots,4$ and refine the mesh
through $N_E=2,\ldots,6$ for each degree, with
$\sigma=k^2+0.5$. The relative field errors use the broken $L^2$
norm over the plasma domain $\Omega=(0,1)$, evaluated by elementwise
GLL quadrature. We also measure the force-balance error using the
numerical field traces at all $M$ plasma interfaces, including the
plasma--vacuum interface:

\begin{equation}
 \begin{aligned}
 E_y&=\frac{\broken{B_{y,h}-B_y}_{L^2}}{\broken{B_y}_{L^2}},
 \qquad
 E_z=\frac{\broken{B_{z,h}-B_z}_{L^2}}{\broken{B_z}_{L^2}},\\
 E_{\mathrm{force}}
 &=\left\|\left(\llb p\rrb_l+\tfrac12\llb|\bm B_h(r_l)|^2\rrb\right)_{l=1}^{M}\right\|_{\ell^\infty}\\
 &=\max_{1\leq l\leq M}
   \left|\llb p\rrb_l+\tfrac12\llb|\bm B_h(r_l)|^2\rrb\right|.
 \end{aligned}
 \label{eq:numerical_force_error}
\end{equation}

\begin{figure}[H]
 \centering
 \includegraphics[width=\textwidth]{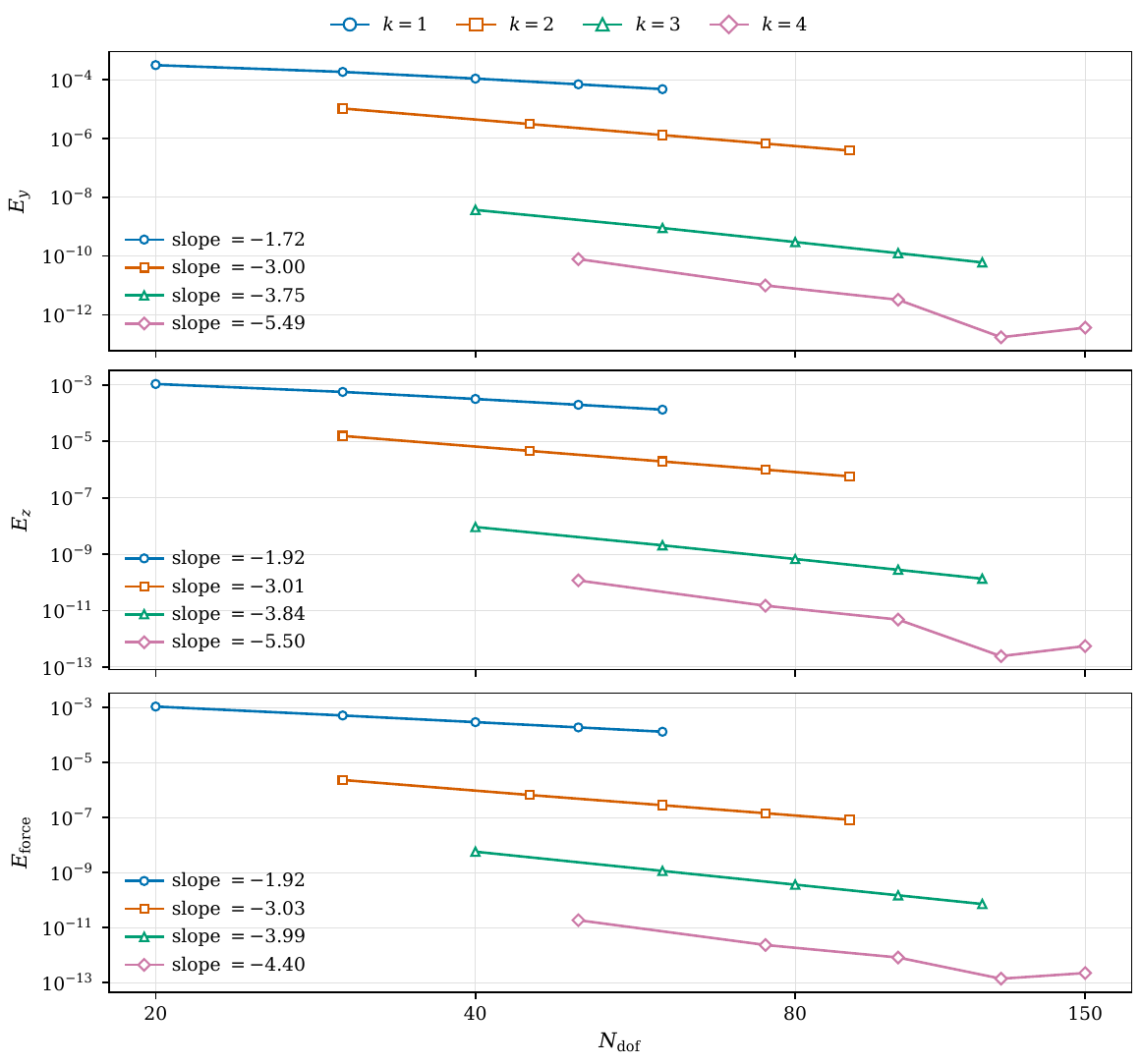}
 \caption{DG convergence for $M=4$ plasma volumes,
 $k=1,\ldots,4$, $N_E=2,\ldots,6$, and $\sigma=k^2+0.5$.
 The scalar degree-of-freedom counts range from $20$ to $150$,
 including the vacuum. The panels show $E_y$ (top), $E_z$ (middle),
 and $E_{\mathrm{force}}$ (bottom), defined in
 \eqref{eq:numerical_force_error}. Reported slopes are least-squares
 fits of $\log E$ against $\log N_{\mathrm{dof}}$ over all five
 mesh sizes for each degree.}
 \label{fig:profile18_convergence}
\end{figure}

Figure~\ref{fig:profile18_convergence} shows decreasing field errors
under mesh refinement and a substantial improvement with increasing
polynomial degree. For $k=1,2,3$, the observed slopes are close to
$-(k+1)$, as expected for smooth
regional fields in elliptic DG problems
\cite{Hesthaven_nodal_08, Beatrice_DGElliptic_08}.
The force-balance error decreases alongside the field errors.

\subsection{Model convergence}
\label{subsec:model_convergence}

We now refine the plasma partition, with $r_l=l/M$, to examine
how the exact MRxMHD family approaches the ideal-MHD equilibrium.
The construction in Section~\ref{subsec:manufactured_equilibria}
separates this approximation into errors in amplitude and phase.
Since $\mu^{\mathrm{ideal}}(x)=1/(2+x)$ decreases with $x$, its
regional average lies between its endpoint values. Using
$b_l=(2\mu_l)^{-1}$ gives
\[
 b(r_{l-1})\leq b_l\leq b(r_l),\qquad
 |b_l-b(x)|\leq\frac{1}{2M},\quad x\in\Omega_l.
\]
The regional phase $\theta_l$ is the linear interpolant of
$\theta$ at the endpoints of $\Omega_l$, so
\[
 |\theta_l(x)-\theta(x)|
 \leq\frac{1}{8M^2}\|\theta''\|_{L^\infty(\Omega)}
 =\frac{1}{32M^2}.
\]
Consequently, the magnetic-field and pressure errors satisfy
\begin{equation}
 \begin{aligned}
 |\bm B_l-\bm B^{\mathrm{ideal}}|
 &\leq |b_l-b|+b|\theta_l-\theta|=O(M^{-1}),\\
 |p_l-p^{\mathrm{ideal}}|
 &=\frac12|b_l-b|(b_l+b)=O(M^{-1}).
 \end{aligned}
 \label{eq:model_field_pressure_rates}
\end{equation}
These bounds are uniform over the plasma regions and imply
$O(M^{-1})$ bounds in the broken $L^2$ norm. The leading bound
comes from the piecewise-constant amplitude; the phase error is
of second order.

The Beltrami volume current approximates the parallel component
of the ideal current. The normalisation
$\mu_lb_l=\mu^{\mathrm{ideal}}(x)b(x)=1/2$ gives them the same
magnitude, so the approximation error is controlled by the regional
phase error:
\begin{equation}
 \begin{aligned}
 \bm J_l
 &=\mu_l\bm B_l
   =\frac12(0,\sin\theta_l,\cos\theta_l),\\
 |\bm J_l-\bm J^{\mathrm{ideal}}_{\parallel}|
 &\leq\frac12|\theta_l-\theta|=O(M^{-2}),
 \qquad x\in\Omega_l.
 \end{aligned}
 \label{eq:model_parallel_current_rate}
\end{equation}
This gives second-order convergence to the ideal parallel current.

The MRxMHD current sheets at plasma interfaces recover the ideal perpendicular current.
Integrating Amp\`ere's law across an internal plasma interface
$r_l$, $l=1,\ldots,M-1$, gives the surface current density
\begin{equation}
 \bm K_l=\bm e_x\times\llb\bm B(r_l)\rrb
 =(b_{l+1}-b_l)(0,-\cos\theta(r_l),\sin\theta(r_l)).
 \label{eq:model_sheet_current}
\end{equation}
Since the phase is continuous across each interface, $\bm K_l$
is perpendicular to the field on both sides. These current sheets
provide the magnetic force balancing the pressure jumps.

Although the sheet currents are concentrated at the interfaces,
their combined contribution approaches the smooth ideal perpendicular
current in a weak sense. Write $\bm J^{\mathrm{vol}}=\bm J_l$
on $\Omega_l$. For $\bm\varphi\in H_0^1(\Omega)^3$, regional
integration by parts gives
\begin{equation}
 \begin{aligned}
 \sum_{l=1}^{M-1}\bm K_l\cdot\bm\varphi(r_l)
   -\int_\Omega\bm J^{\mathrm{ideal}}_\perp\cdot\bm\varphi \,\mathrm dx
 = \int_\Omega(\bm B-\bm B^{\mathrm{ideal}})
       \cdot(\bm e_x\times\bm\varphi') \,\mathrm dx
 -\int_\Omega(\bm J^{\mathrm{vol}}
       -\bm J^{\mathrm{ideal}}_\parallel)\cdot\bm\varphi\,\mathrm dx.
 \end{aligned}
 \label{eq:model_sheet_identity}
\end{equation}
The endpoint terms vanish because $\bm\varphi=0$ on
$\partial\Omega$. Applying Cauchy--Schwarz and
\eqref{eq:model_field_pressure_rates}--\eqref{eq:model_parallel_current_rate}
yields
\begin{equation}
 \left|\sum_{l=1}^{M-1}\bm K_l\cdot\bm\varphi(r_l)
 -\int_\Omega\bm J^{\mathrm{ideal}}_\perp\cdot\bm\varphi\,\mathrm dx\right|
 \leq\frac{C}{M}\|\bm\varphi\|_{H^1(\Omega)},
 \label{eq:model_sheet_weak_rate}
\end{equation}
with $C$ independent of $M$. Thus, for this family, the volume
and sheet currents recover the parallel and perpendicular ideal
currents, respectively. This explains how the ideal pressure
gradient is recovered as the plasma partition is refined, even
though the field remains force-free within each relaxed region
\cite{Dennis_InfiniteInterface_13}.

\begin{figure}[H]
 \centering
 \includegraphics[width=0.8\textwidth]{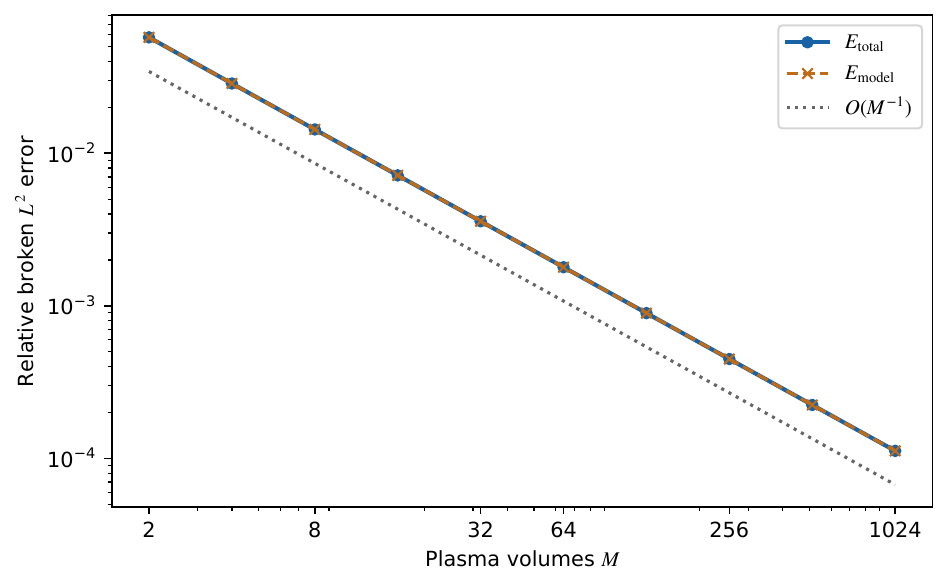}
 \caption{Model convergence for
 $M=2,4,\ldots,1024$, $k=3$, $N_E=2$ elements per region,
 and $\sigma=9.5$. The total and model field errors are shown
 with an $O(M^{-1})$ guide. Both use the broken $L^2$ norm
 over the plasma domain, normalised by the ideal-field norm.}
 \label{fig:model_convergence}
\end{figure}

For the numerical study, we take $M=2,4,\ldots,1024$ with fixed
$k=3$, $N_E=2$, and $\sigma=9.5$. Increasing $M$ also refines the
DG mesh in the plasma, so we separate the total field error into
model and discretisation contributions:
\begin{equation}
 \begin{aligned}
 \bm E_{\mathrm{total}}
 &=\bm B_h-\bm B^{\mathrm{ideal}}\\
 &=(\bm B-\bm B^{\mathrm{ideal}})+(\bm B_h-\bm B)
  =\bm E_{\mathrm{model}}+\bm E_{\mathrm{DG}}.
 \end{aligned}
 \label{eq:ideal_field_error_decomposition}
\end{equation}
All three relative errors use the same ideal-field normalisation:
\begin{equation}
 E_\star(M)=\frac{\broken{\bm E_\star}_{L^2}}
                    {\broken{\bm B^{\mathrm{ideal}}}_{L^2}},
 \qquad \star\in\{\mathrm{total},\mathrm{model},\mathrm{DG}\}.
 \label{eq:ideal_relative_errors}
\end{equation}
The norms are evaluated over $\Omega=(0,1)$ using elementwise
GLL quadrature, as in Section~\ref{subsec:convergence_study}.
The triangle and reverse triangle inequalities give
\begin{equation}
 E_{\mathrm{total}}\leq E_{\mathrm{model}}+E_{\mathrm{DG}},\qquad
 |E_{\mathrm{total}}-E_{\mathrm{model}}|\leq E_{\mathrm{DG}}.
 \label{eq:ideal_error_separation}
\end{equation}
Figure~\ref{fig:model_convergence} shows first-order decay of
the model and total field errors, consistent with
\eqref{eq:model_field_pressure_rates}. Throughout the computed
sweep, $E_{\mathrm{DG}}/E_{\mathrm{model}}<7.6\times10^{-5}$.
Hence the two plotted errors are nearly indistinguishable, and
the observed rate measures convergence of the MRxMHD profiles
to the ideal equilibrium.

\section{Conclusions and future work}\label{sec:Conclusion}
We formulated the fixed-interface MRxMHD equilibrium problem in
Cartesian slabs as a constrained nonlinear residual. This formulation 
combines a Nitsche-stabilised Helmholtz operator
in each plasma volume with nonlinear force balance at
each interface. Under the regional non-resonance assumption, we established a bound on the broken
$H^2$ error in $B_y$ in terms of a residual norm measuring volume and
trace contributions. For admissible fields satisfying the same
prescribed toroidal-flux and rotational-transform constraints, this
estimate establishes uniqueness of an existing strong equilibrium.
Equilibrium existence additionally
requires compatible pressure jumps and endpoint and vacuum data, as
explained in Remark~\ref{rem:fixed_data_compatibility}.

The IPDG spectral-element discretisation and nonlinear solver using reconstructed interface data were assessed against an exact MRxMHD family from a smooth ideal-MHD equilibrium. Four-volume tests show the expected field convergence under DG discretisation. For this MRxMHD family, uniform refinement of the plasma partition demonstrated first-order convergence of the magnetic field to the smooth ideal-MHD reference. 

Future work will address discrete stability and convergence and will extend the analysis to equilibrium families with different physical constraints. Extensions to two-dimensional
Hahm--Kulsrud--Taylor geometry and three-dimensional
stellarator geometry will test the formulation in more practical geometries. Adjoint methods consistent with the DG
discretisation will also be developed for interface optimisation.

\section*{Acknowledgements}
We dedicate this study to Professor R.L. Dewar, the founder
of the theoretical model discussed herein, whose pioneering
contributions have profoundly shaped the development of
relaxed magnetohydrodynamics. This research was supported by the Australian Government
through the Australian Government Research Training Program
(RTP) Scholarship.

The source code is available at \url{https://github.com/tomtangtrp/DGMRxMHD1D}. 
All source code in this project was originally written by
Rongping Tang. GPT6-Astra subsequently assisted with
improvements to the JAX implementation, overall code
refinement, and minor language polishing of the manuscript of this paper.
Rongping Tang remains responsible for reviewing the changes,
validating the numerical results, and interpreting the
scientific findings.

\appendix
\section{Appendices}
\subsection{Trace estimates} \label{app:trace-estimates}
\begin{lemma}[Summed trace estimates on interfaces] 
Let
\[
    V=\bigoplus_{l=1}^{M} H^2(\Omega_l),
    \qquad 
    \Omega_l=(r_{l-1},r_l),
\]
with broken norm
\[
\broken{w}_{H^2}^2
=
\sum_{l=1}^{M}
\|w_l\|_{H^2(\Omega_l)}^2,
\qquad w_l:=w|_{\Omega_l}.
\]
Then there exist constants
\[
C_{\rm avg}^{(0)},\ C_{\rm jump}^{(0)},\ 
C_{\rm avg}^{(1)},\ C_{\rm jump}^{(1)} >0
\]
such that for all \(w\in V\),
\begin{align}
\left(
\sum_{l=1}^{M-1} \{w(r_l)\}^2
\right)^{1/2}
&\le C_{\rm avg}^{(0)} \broken{w}_{H^2},
&
\left(
\sum_{l=1}^{M-1} \llb w(r_l)\rrb^2
\right)^{1/2}
&\le C_{\rm jump}^{(0)} \broken{w}_{H^2},
\\
\left(
\sum_{l=1}^{M-1} \{w'(r_l)\}^2
\right)^{1/2}
&\le C_{\rm avg}^{(1)} \broken{w}_{H^2},
&
\left(
\sum_{l=1}^{M-1} \llb w'(r_l)\rrb^2
\right)^{1/2}
&\le C_{\rm jump}^{(1)} \broken{w}_{H^2}.
\end{align}
In particular, by taking
\[
C_{tr}
:=
\max\left\{
C_{\rm avg}^{(0)},C_{\rm jump}^{(0)},
C_{\rm avg}^{(1)},C_{\rm jump}^{(1)}
\right\},
\]
all four estimates hold with the same constant \(C_{tr}\).
\end{lemma}

\begin{proof}
For each bounded interval \(\Omega_j=(r_{j-1},r_j)\), the one-dimensional trace theorem
\cite[p.~272]{Evans_pde_10} gives constants \(D_j^{(0)},D_j^{(1)}>0\) such that
\begin{align}
|w_j(r_{j-1}^{+})|^2+|w_j(r_j^{-})|^2
&\le
D_j^{(0)}
\left(
\|w_j\|_{L^2(\Omega_j)}^2
+
\|w_j'\|_{L^2(\Omega_j)}^2
\right),
\\
|w_j'(r_{j-1}^{+})|^2+|w_j'(r_j^{-})|^2
&\le
D_j^{(1)}
\left(
\|w_j'\|_{L^2(\Omega_j)}^2
+
\|w_j''\|_{L^2(\Omega_j)}^2
\right).
\end{align}
Here the second estimate is obtained by applying the trace theorem to \(w_j'\in H^1(\Omega_j)\).

Let
\[
D^{(0)}:=\max_{1\le j\le M}D_j^{(0)},
\qquad
D^{(1)}:=\max_{1\le j\le M}D_j^{(1)}.
\]
Then, summing over the interior interfaces \(r_l\), \(l=1,\ldots,M-1\), gives
\begin{align}
\sum_{l=1}^{M-1}
\left(
|w_l(r_l^-)|^2
+
|w_{l+1}(r_l^+)|^2
\right)
&\le
D^{(0)}
\sum_{j=1}^{M}
\left(
\|w_j\|_{L^2(\Omega_j)}^2
+
\|w_j'\|_{L^2(\Omega_j)}^2
\right)
\nonumber\\
&\le
D^{(0)} \broken{w}_{H^2}^2,
\label{eq:side-trace-w}
\\
\sum_{l=1}^{M-1}
\left(
|w_l'(r_l^-)|^2
+
|w_{l+1}'(r_l^+)|^2
\right)
&\le
D^{(1)}
\sum_{j=1}^{M}
\left(
\|w_j'\|_{L^2(\Omega_j)}^2
+
\|w_j''\|_{L^2(\Omega_j)}^2
\right)
\nonumber\\
&\le
D^{(1)} \broken{w}_{H^2}^2.
\label{eq:side-trace-wprime}
\end{align}

For the average and jump of \(w\), using
\[
\{w(r_l)\} = \frac12\left(w_l(r_l^-) + w_{l+1}(r_l^+)\right),
\qquad
\llb w(r_l)\rrb = w_{l+1}(r_l^+) - w_l(r_l^-),
\]
we have
\begin{align}
\{w(r_l)\}^2 &\le \frac12 \left( |w_l(r_l^-)|^2 + |w_{l+1}(r_l^+)|^2 \right),
\\
\llb w(r_l)\rrb^2 &\le 2 \left( |w_l(r_l^-)|^2 + |w_{l+1}(r_l^+)|^2 \right).
\end{align}
Therefore, by \eqref{eq:side-trace-w},
\begin{align}
\sum_{l=1}^{M-1}\{w(r_l)\}^2 &\le \frac{D^{(0)}}{2}\broken{w}_{H^2}^2, \\
\sum_{l=1}^{M-1}\llb w(r_l)\rrb^2 &\le 2D^{(0)}\broken{w}_{H^2}^2.
\end{align}
Hence one may take
\[
C_{\rm avg}^{(0)}=\sqrt{\frac{D^{(0)}}{2}},
\qquad
C_{\rm jump}^{(0)}=\sqrt{2D^{(0)}}.
\]

The same argument applied to \(w'\) gives
\begin{align}
\sum_{l=1}^{M-1}\{w'(r_l)\}^2
&\le
\frac{D^{(1)}}{2}\broken{w}_{H^2}^2,
\\
\sum_{l=1}^{M-1}\llb w'(r_l)\rrb^2
&\le
2D^{(1)}\broken{w}_{H^2}^2.
\end{align}
Thus one may take
\[
C_{\rm avg}^{(1)}=\sqrt{\frac{D^{(1)}}{2}},
\qquad
C_{\rm jump}^{(1)}=\sqrt{2D^{(1)}}.
\]

Finally, if a single trace constant is desired, define
\[
C_{tr}
:=
\sqrt{2\max\{D^{(0)},D^{(1)}\}}.
\]
This constant dominates all four constants above, and therefore all four estimates hold with \(C_{tr}\).
\end{proof}

\begin{lemma}[Endpoint trace estimates]
\label{lemma:endpoint}
There exists a constant $C_{\rm end}>0$, depending only on the
partition $\{\Omega_l\}_{l=1}^{M}$, such that for every $v\in V$,
\[
    \left(
    \sum_{l=1}^{M}
    \left(
    |v_l(r_{l-1}^+)|^2
    +
    |v_l(r_l^-)|^2
    +
    |v_l'(r_{l-1}^+)|^2
    +
    |v_l'(r_l^-)|^2
    \right)
    \right)^{1/2}
    \le
    C_{\rm end}\broken{v}_{H^2}.
\]
\end{lemma}

\begin{proof}
By the one-dimensional trace theorem on each bounded interval
$\Omega_l=(r_{l-1},r_l)$,
\[
    |v_l(r_{l-1}^+)|^2
    + |v_l(r_l^-)|^2
    \le D_l^{(0)} \left( \|v_l\|_{L^2(\Omega_l)}^2
    + \|v_l'\|_{L^2(\Omega_l)}^2 \right),
\]
and, by applying the trace theorem to
$v_l'\in H^1(\Omega_l)$,
\[
    |v_l'(r_{l-1}^+)|^2
    + |v_l'(r_l^-)|^2
    \le D_l^{(1)} \left( \|v_l'\|_{L^2(\Omega_l)}^2
    + \|v_l''\|_{L^2(\Omega_l)}^2 \right).
\]
Let
\[
    D^{(0)} := \max_{1\le l\le M}D_l^{(0)},
    \qquad
    D^{(1)} := \max_{1\le l\le M}D_l^{(1)}.
\]
Summing over $l=1,\dots,M$ gives
\[
\begin{aligned}
    \sum_{l=1}^{M}
    \left(
    |v_l(r_{l-1}^+)|^2
    + |v_l(r_l^-)|^2
    + |v_l'(r_{l-1}^+)|^2
    + |v_l'(r_l^-)|^2
    \right)
    \le \left( D^{(0)}+D^{(1)} \right) \broken{v}_{H^2}^2.
\end{aligned}
\]
Thus one may take
\[
    C_{\rm end}:=\sqrt{D^{(0)}+D^{(1)}}.
\]
\end{proof}

\begin{lemma}[Derivative jump estimates]
\label{lemma:derivative_jump}
Assume that
\[
    \mu_{\min} := \min_{1\le l\le M}|\mu_l| >0.
\]
Then, for every $u,v\in V$,
\begin{align}
    \left\|
    \llb
    \frac{1}{\mu_l^2}
    u'(r_l)v'(r_l)
    \rrb
    \right\|_{l^2}
    &\le
    \frac{D^{(1)}}{\mu_{\min}^2}
    \broken{u}_{H^2}
    \broken{v}_{H^2},
    \label{ineq:weighted_jump_product}
    \\
    \left\|
    \llb
    \frac{1}{2\mu_l^2}
    |u'(r_l)|^2
    \rrb
    \right\|_{l^2}
    &\le
    \frac{D^{(1)}}{2\mu_{\min}^2}
    \broken{u}_{H^2}^2.
    \label{ineq:weighted_jump_square}
\end{align}
Since
\[
    D^{(1)} \le \frac{C_{tr}^2}{2},
\]
it also follows that
\begin{align}
    \left\| \llb \frac{1}{\mu_l^2} u'(r_l)v'(r_l) \rrb \right\|_{l^2}
    &\le \frac{C_{tr}^2}{2\mu_{\min}^2} \broken{u}_{H^2} \broken{v}_{H^2}, \\
    \left\| \llb \frac{1}{2\mu_l^2}|u'(r_l)|^2 \rrb \right\|_{l^2}
    &\le \frac{C_{tr}^2}{4\mu_{\min}^2} \broken{u}_{H^2}^2.
\end{align}
\end{lemma}

\begin{proof}
For $l=1,\dots,M-1$, set
\[
    a_l^-:=|u_l'(r_l^-)|,
    \qquad
    a_l^+:=|u_{l+1}'(r_l^+)|,
\]
and define $b_l^\pm$ similarly using $v$. By the definition of the
weighted jump,
\[
    \left| \llb \frac{1}{\mu_l^2} u'(r_l)v'(r_l) \rrb \right|
    \le \frac{1}{\mu_{\min}^2} \left( a_l^+b_l^+ + a_l^-b_l^- \right).
\]
Taking the $l^2$ norm, applying the triangle inequality and the
discrete H\"older inequality, and using
$\|\cdot\|_{l^4}\le\|\cdot\|_{l^2}$ gives
\begin{align*}
    \left\| \llb \frac{1}{\mu_l^2} u'(r_l)v'(r_l) \rrb \right\|_{l^2}
    &\le \frac{1}{\mu_{\min}^2} \left( \|a^+\|_{l^2}\|b^+\|_{l^2}
    + \|a^-\|_{l^2}\|b^-\|_{l^2} \right) \\
    &\le \frac{1}{\mu_{\min}^2} \left( \|a^+\|_{l^2}^2+\|a^-\|_{l^2}^2 \right)^{1/2}
    \left( \|b^+\|_{l^2}^2+\|b^-\|_{l^2}^2 \right)^{1/2}.
\end{align*}
The side-trace estimate \eqref{eq:side-trace-wprime} yields
\[
    \left\| \llb \frac{1}{\mu_l^2} u'(r_l)v'(r_l) \rrb \right\|_{l^2}
    \le \frac{D^{(1)}}{\mu_{\min}^2} \broken{u}_{H^2} \broken{v}_{H^2}.
\]
This proves \eqref{ineq:weighted_jump_product}. Taking $v=u$ and
multiplying by $1/2$ gives
\eqref{ineq:weighted_jump_square}.
\end{proof}

\subsection{Proof of the local continuity theorem \ref{thm:cont} }
\label{app:proof-local-continuity}
\begin{proof}
    We regroup the terms as $a(B_y, v) = T_1 +T_2 + T_3 + T_4$.
\begin{enumerate}
\item[(1)] Volume terms $T_1$: 
By definition of the broken norm \eqref{def:brokenH2_norm} and using the Cauchy-Schwarz inequality, we have:
\begin{align}
    \left|\sum\limits_{l=1}^{M} \int_{\Omega_l} B'_y v' \diff x \right| &\leq \broken{B_y}_{H^2}  \broken{v}_{H^2}, \nonumber \\ 
    \left|\sum\limits_{l=1}^{M} \mu^2_l \int_{\Omega_l} B_y v \diff x \right| &\leq \mu^2_{\max} \broken{B_y}_{H^2} \broken{v}_{H^2},
\end{align}
therefore
\begin{align}
    |T_1| \leq (1 + \mu^2_{\max}) \broken{B_y}_{H^2} \broken{v}_{H^2}.
\end{align}
\item[(2)] Linear interface terms $T_2$:
Using the discrete Cauchy-Schwarz inequality and the trace estimate in Appendix~\ref{app:trace-estimates}:
\begin{align}
    \left| \sum\limits_{l=1}^{M-1} \llb B_y'(r_l) \rrb  \{ v(r_l) \} \right| \leq \Big(\sum\limits_{l=1}^{M-1} \llb B'_y(r_l) \rrb^2 \Big)^{1/2}  \Big(\sum\limits_{l=1}^{M-1} \{ v(r_l) \} ^2 \Big)^{1/2} \leq C^2_{tr} \broken{B_y}_{H^2} \broken{v}_{H^2}. \label{a_ibp_1} 
\end{align}
Similarly,
\begin{align}
    \left| \sum\limits_{l=1}^{M-1} \{ B_y'(r_l) \}  \llb v(r_l) \rrb \right| &\leq 
    C^2_{tr} \broken{B_y}_{H^2} \broken{v}_{H^2}, \label{a_ibp_2} \\
    \left| \epsilon \sum\limits_{l=1}^{M-1} \llb B_y(r_l) \rrb \{ v'(r_l) \} \right| &\leq
    |\epsilon| C^2_{tr} \broken{B_y}_{H^2} \broken{v}_{H^2}, \label{a_eps_estimate_1} \\
    \left| \sum\limits_{l=1}^{M-1} \tau_l \llb B_y(r_l) \rrb  \llb v(r_l) \rrb \right| &\leq
    \tau_{\max} C^2_{tr} \broken{B_y}_{H^2} \broken{v}_{H^2}. \label{a_tau_estimate_1}
\end{align}
Therefore, 
\begin{align}
    |T_2| \leq (2 + | \epsilon | + \tau_{\max}) C^2_{tr}  \broken{B_y}_{H^2} \broken{v}_{H^2}.
\end{align}
\item[(3)] Boundary terms $T_3$:

By Lemma~\ref{lemma:endpoint} and the Cauchy--Schwarz inequality,
\begin{align}
    \left| B_y'(r_0)v(r_0) - B_y'(r_M)v(r_M) \right|
    &\leq C_{\rm end}^2 \broken{B_y}_{H^2} \broken{v}_{H^2}, \nonumber \\
    \left| \epsilon B_y(r_0)v'(r_0) - \epsilon B_y(r_M)v'(r_M) \right|
    &\leq |\epsilon|C_{\rm end}^2 \broken{B_y}_{H^2} \broken{v}_{H^2}, \nonumber\\
    \left| \tau_0B_y(r_0)v(r_0) + \tau_MB_y(r_M)v(r_M) \right|
    &\leq \tau_{\max}C_{\rm end}^2 \broken{B_y}_{H^2} \broken{v}_{H^2}.
\end{align}
Therefore,
\begin{align}
    |T_3| \leq \left( 1+|\epsilon|+\tau_{\max} \right) C_{\rm end}^2 \broken{B_y}_{H^2} \broken{v}_{H^2}.
\end{align}
\item[(4)] Non-linear interface terms $T_4$:
Since $B_y \in S_{R, d_{\min}}$, we have $| \{ B_y(r_l) \}| > d_{\min}$ for $l=1, \cdots, M-1$ and $\broken{B_y}_{H^2} < R $.
Then for the pressure terms:
\begin{align}
    \left( \sum\limits_{l=1}^{M-1} \left|  \frac{\llb p \rrb_l}{ \{  B_y(r_l) \} }   \right|^2 \right)^{1/2} \leq \frac{1}{d_{\min}} \| \llb p \rrb \|_{l^2}.
\end{align}
For the quadratic terms, Lemma~\ref{lemma:derivative_jump} gives
\begin{align} 
    \left\| \llb \frac{1}{2\mu_l^2} |B_y'(r_l)|^2 \rrb \right\|_{l^2}
    \leq \frac{D^{(1)}}{2\mu_{\min}^2} \broken{B_y}_{H^2}^2 \nonumber
    \leq \frac{C_{tr}^2}{4\mu_{\min}^2} \broken{B_y}_{H^2}^2 \nonumber
    \leq \frac{C_{tr}^2 R}{4\mu_{\min}^2} \broken{B_y}_{H^2}.
\end{align}
Therefore,
\begin{align} 
    \left( \sum_{l=1}^{M-1} |\Theta_l(B_y)|^2 \right)^{1/2}
    \leq  \frac{1}{d_{\min}} \|\llb p\rrb\|_{l^2}
         + \frac{C_{tr}^2R} {4d_{\min}\mu_{\min}^2} \broken{B_y}_{H^2}.
\end{align}
Using the discrete Cauchy--Schwarz inequality and the trace estimates,
\begin{align}
    \left| \epsilon \sum_{l=1}^{M-1} \Theta_l(B_y) \{v'(r_l)\} \right|
    &\le |\epsilon| \left( \sum_{l=1}^{M-1} |\Theta_l(B_y)|^2 \right)^{1/2}
    \left( \sum_{l=1}^{M-1} |\{v'(r_l)\}|^2 \right)^{1/2} \nonumber\\
    &\le \frac{ |\epsilon|C_{tr} }{ d_{\min} } \|\llb p\rrb\|_{l^2} \broken{v}_{H^2}
    + \frac{ |\epsilon|C_{tr}^3R }{ 4d_{\min}\mu_{\min}^2 }\broken{B_y}_{H^2} \broken{v}_{H^2},
\end{align}
and
\begin{align}
    \left| \sum_{l=1}^{M-1} \tau_l \Theta_l(B_y) \llb v(r_l)\rrb \right|
    &\le \tau_{\max} \left( \sum_{l=1}^{M-1} |\Theta_l(B_y)|^2 \right)^{1/2} \left( \sum_{l=1}^{M-1} |\llb v(r_l)\rrb|^2 \right)^{1/2} \nonumber\\
    &\le \frac{ \tau_{\max}C_{tr}}{ d_{\min} } \|\llb p\rrb\|_{l^2} \broken{v}_{H^2} \nonumber
    + \frac{ \tau_{\max}C_{tr}^3R }{ 4d_{\min}\mu_{\min}^2 } \broken{B_y}_{H^2} \broken{v}_{H^2}.
\end{align}
Thus,
\begin{align}
    |T_4| \le{}& \frac{ (|\epsilon|+\tau_{\max})C_{tr} }{ d_{\min} } \|\llb p\rrb\|_{l^2} \broken{v}_{H^2} + \frac{ (|\epsilon|+\tau_{\max})C_{tr}^3R }{ 4d_{\min}\mu_{\min}^2}
    \broken{B_y}_{H^2} \broken{v}_{H^2}.
\end{align}
\end{enumerate}
Combining the estimates and using $ |\epsilon|\leq1 $ for the Nitsche choices $ \epsilon\in\{-1,0,1\} $ yields
\begin{align}
    | a (B_y, v) | \leq \alpha \broken{B_y}_{H^2} \broken{v}_{H^2} + \frac{(1+\tau_{\max})C_{tr}}{d_{\min}}  \| \llb p\rrb \|_{l^2}\broken{v}_{H^2},
\end{align}
where 
\begin{align}
    \alpha = 1 + \mu^2_{\max} + (2+|\epsilon| + \tau_{\max}) C^2_{tr} + (1 +  |\epsilon| + \tau_{\max}) C^2_{\rm end} + \frac{ ( | \epsilon | + \tau_{\max}) C^3_{tr}R}{4 d_{\min}\mu^2_{\min}}.
\end{align}
\end{proof}

\subsection{Proof of boundedness of the linearised nonlinear operator}
\label{app:proof-bounded-DN}
\begin{proof}[Proof of Lemma~\ref{lemma:bounded_DN}]
Fix $B_y\in S_{R,d_{\min}}$. Since $B_y$ is fixed, all coefficients
depending on $B_y$ in $D_w\Theta_l(B_y)$ are fixed. Hence
$w\mapsto D_w\Theta_l(B_y)$ is linear, and therefore
$w\mapsto D\mathcal N(B_y)[w]$ is linear. 
We first estimate the sequence
\[
    D_w\Theta(B_y)
    := \left( D_w\Theta_l(B_y) \right)_{l=1}^{M-1}.
\]
By \eqref{eq:D_w}, the denominator bound, and
Lemma~\ref{lemma:derivative_jump},
\begin{align}
    \left\| \frac{ \llb \frac{1}{\mu_l^2} B_y'(r_l)w'(r_l) \rrb }{ \{B_y(r_l)\} } \right\|_{l^2}
    &\leq \frac{1}{d_{\min}} \left\| \llb \frac{1}{\mu_l^2} B_y'(r_l)w'(r_l) \rrb \right\|_{l^2}
    \nonumber\\
    &\leq \frac{C_{tr}^2} {2d_{\min}\mu_{\min}^2} \broken{B_y}_{H^2} \broken{w}_{H^2} \nonumber\\
    &\leq \frac{C_{tr}^2R} {2d_{\min}\mu_{\min}^2} \broken{w}_{H^2}.
    \label{ineq:bounded_DTheta_first}
\end{align}
Moreover,
\begin{align}
    \left\| \frac{ \llb p\rrb_l + \llb \frac{1}{2\mu_l^2} |B_y'(r_l)|^2 \rrb }{ \{B_y(r_l)\}^2
    } \{w(r_l)\} \right\|_{l^2}
    &\leq \frac{ \|\{w(r_l)\}\|_{l^\infty} }{ d_{\min}^2 } \left( \|\llb p\rrb\|_{l^2}
    + \left\| \llb \frac{1}{2\mu_l^2} |B_y'(r_l)|^2 \rrb \right\|_{l^2} \right) \nonumber \\
    &\leq \frac{C_{tr}}{d_{\min}^2} \left( \|\llb p\rrb\|_{l^2} +
    \frac{C_{tr}^2R^2} {4\mu_{\min}^2} \right) \broken{w}_{H^2}.
    \label{ineq:bounded_DTheta_second}
\end{align}
Combining \eqref{ineq:bounded_DTheta_first} and \eqref{ineq:bounded_DTheta_second} gives
\begin{align}
    \|D_w\Theta(B_y)\|_{l^2}
    &\leq C_{D\Theta} \broken{w}_{H^2}, \label{ineq:bounded_DTheta}
\end{align}
where
\begin{align}
    C_{D\Theta} 
    :={}& \frac{C_{tr}^2R} {2d_{\min}\mu_{\min}^2}
    + \frac{C_{tr}}{d_{\min}^2} \left( \|\llb p\rrb\|_{l^2} + \frac{C_{tr}^2R^2} {4\mu_{\min}^2}
    \right).
    \label{def:C_DTheta}
\end{align}

For $w,v\in V$, the discrete Cauchy--Schwarz inequality and the trace
estimates give
\begin{align}
    \left| \langle D\mathcal N(B_y)[w],v\rangle \right|
    &\leq \|\llb w'(r_l)\rrb\|_{l^2} \|\{v(r_l)\}\|_{l^2}
    + |\epsilon| \|D_w\Theta(B_y)\|_{l^2} \|\{v'(r_l)\}\|_{l^2}
    \nonumber\\
    &\quad+ \tau_{\max} \|D_w\Theta(B_y)\|_{l^2} \|\llb v(r_l)\rrb\|_{l^2}
    \nonumber \\ 
    &\leq C_{tr}^2 \broken{w}_{H^2} \broken{v}_{H^2}
    + \left( |\epsilon|+\tau_{\max} \right) C_{tr}C_{D\Theta} \broken{w}_{H^2} \broken{v}_{H^2} \nonumber \\
    & = C_{D\mathcal N} \broken{w}_{H^2} \broken{v}_{H^2}, \label{ineq:bounded_DN_pairing}
\end{align}
where
\[
    C_{D\mathcal N} := C_{tr}^2 + \left( |\epsilon|+\tau_{\max} \right) C_{tr}C_{D\Theta}.
\]
Taking the supremum over all $v\in V$ satisfying
$\broken{v}_{H^2}\leq1$ yields
\[
    \|D\mathcal N(B_y)[w]\|_{V'}
    \leq C_{D\mathcal N} \broken{w}_{H^2}.
\]
Thus
\[
    D\mathcal N(B_y)\in\mathcal L(V,V').
\]

Together with \eqref{ineq:bounded_A}, this yields
\[
 \|DF(B_y)[w]\|_{V'}
 \le\|\mathcal A(w)\|_{V'}+\|D\mathcal N(B_y)[w]\|_{V'}
 \le(C_{\mathcal A}+C_{D\mathcal N})\broken{w}_{H^2}.
\]
\end{proof}

\subsection{Fr\'echet remainder estimate}
\label{app:proof-frechet-differentiability}
This gives the quantitative remainder bound for
Proposition~\ref{prop:residual_regularity}.
\begin{proof}[Quadratic remainder in Proposition~\ref{prop:residual_regularity}]
Fix $B_y\in S_{R,d_{\min}}$. We now estimate the Fr\'echet remainder. Since $S_{R,d_{\min}}$ is open, there exists
$\widetilde\rho>0$ such that
\[
    B_y+w\in S_{R,d_{\min}}
    \qquad
    \text{whenever }
    \broken{w}_{H^2}<\widetilde\rho.
\]
Shrinking $\widetilde\rho$ if necessary, take $\widetilde\rho\le1$ and assume
\[
    C_{tr}\widetilde\rho < \frac{d_{\min}}{2}.
\]
Consequently,
\[
    |\{w(r_l)\}| < \frac{d_{\min}}{2},
    \qquad
    l=1,\dots,M-1,
\]
and
\[
    |\{B_y(r_l)\}+\{w(r_l)\}| = |\{(B_y+w)(r_l)\}| > d_{\min}.
\]
In particular,
\[
    |\{B_y(r_l)\}+\{w(r_l)\}| > \frac{d_{\min}}{2},
\]
which is the weaker denominator bound used below.

To prove that $\mathcal N$ is Fr\'echet differentiable at $B_y$, it
suffices to show
\begin{align}
    \left\|
    \mathcal N(B_y+w) - \mathcal N(B_y) - D\mathcal N(B_y)[w] \right\|_{V'}
    = o\!\left( \broken{w}_{H^2} \right)
    \label{eq:Frechet_remainder}
\end{align}
as $\broken{w}_{H^2}\to0$.
The linear interface term
\[
    \sum_{l=1}^{M-1} \llb B_y'(r_l)\rrb \{v(r_l)\}
\]
does not contribute to the remainder. It therefore remains only to
estimate the terms involving $\Theta_l$.

For each interface, define
\begin{align}
    N_l :={}& \llb p\rrb_l + \llb \frac{1}{2\mu_l^2} |B_y'(r_l)|^2 \rrb, \\
    \delta N_l :={}& \llb \frac{1}{2\mu_l^2} |(B_y+w)'(r_l)|^2 \rrb 
    - \llb \frac{1}{2\mu_l^2} |B_y'(r_l)|^2 \rrb \nonumber\\
    ={}& \llb \frac{1}{\mu_l^2} B_y'(r_l)w'(r_l) \rrb
    + \llb \frac{1}{2\mu_l^2} |w'(r_l)|^2 \rrb.
\end{align}
Then
\begin{align}
    N_l+\delta N_l 
    = \llb p\rrb_l + \llb \frac{1}{2\mu_l^2} |(B_y+w)'(r_l)|^2 \rrb.
\end{align}
Define the interface remainder
\[
    \mathcal R_l(B_y,w) := \Theta_l(B_y+w) - \Theta_l(B_y) - D_w\Theta_l(B_y).
\]
A direct algebraic expansion gives
\begin{align}
    \mathcal R_l(B_y,w)
    ={}& \underbrace{ \left( N_l+\delta N_l \right) \left(
    \frac{1}{ \{B_y(r_l)\}+\{w(r_l)\} }
    - \frac{1}{\{B_y(r_l)\}}
    + \frac{\{w(r_l)\}}{\{B_y(r_l)\}^2} \right) }_{T_{1,l}}
    \nonumber\\
    &- \underbrace{ \left( \llb \frac{1}{\mu_l^2}B_y'(r_l)w'(r_l)\rrb
    + \llb \frac{1}{2\mu_l^2} |w'(r_l)|^2 \rrb \right) \frac{\{w(r_l)\}}{\{B_y(r_l)\}^2} }_{T_{2,l}}
    + \underbrace{ \frac{ \llb \frac{1}{2\mu_l^2} |w'(r_l)|^2 \rrb }{ \{B_y(r_l)\} } }_{T_{3,l}}.
    \label{eq:Theta_remainder_decomposition}
\end{align}
Define the interface sequences
\[
    \mathcal R := \left( \mathcal R_l \right)_{l=1}^{M-1}, 
    \qquad T_j := \left( T_{j,l} \right)_{l=1}^{M-1}, \quad j=1,2,3.
\]
Then
\[
    \|\mathcal R\|_{l^2} \leq \|T_1\|_{l^2} + \|T_2\|_{l^2} + \|T_3\|_{l^2}.
\]

For $T_1$, the reciprocal identity gives
\begin{align}
    \left| \frac{1}{ \{B_y(r_l)\}+\{w(r_l)\} }
    - \frac{1}{\{B_y(r_l)\}}
    + \frac{\{w(r_l)\}}{\{B_y(r_l)\}^2} \right|
    &= \left| \frac{ \{w(r_l)\}^2 }{ \{B_y(r_l)\}^2 \left( \{B_y(r_l)\}+\{w(r_l)\} \right) } \right|
    \leq \frac{ 2|\{w(r_l)\}|^2 }{ d_{\min}^3 }.
\end{align}
Therefore,
\begin{align}
    \|T_1\|_{l^2}
    \leq
    \frac{2}{d_{\min}^3} \|N+\delta N\|_{l^\infty} \|\{w(r_l)\}^2\|_{l^2}
    \leq \frac{2}{d_{\min}^3} \|N+\delta N\|_{l^2} \|\{w(r_l)\}^2\|_{l^2}.
\end{align}
By Lemma~\ref{lemma:derivative_jump},
\begin{align}
    \|N+\delta N\|_{l^2} 
    &\leq \|\llb p\rrb\|_{l^2}
    + \left\| \llb \frac{1}{2\mu_l^2} |(B_y+w)'(r_l)|^2 \rrb \right\|_{l^2}
    \nonumber\\
    &\leq \|\llb p\rrb\|_{l^2}
    + \frac{C_{tr}^2} {4\mu_{\min}^2} \broken{B_y+w}_{H^2}^2 \nonumber\\
    &\leq \|\llb p\rrb\|_{l^2}
    + \frac{C_{tr}^2R^2} {4\mu_{\min}^2}.
\end{align}
Moreover,
\begin{align}
    \|\{w(r_l)\}^2\|_{l^2}
    = \|\{w(r_l)\}\|_{l^4}^2
    \leq \|\{w(r_l)\}\|_{l^2}^2
    \leq C_{tr}^2 \broken{w}_{H^2}^2.
\end{align}
Hence
\begin{align}
    \|T_1\|_{l^2}
    \leq \frac{2C_{tr}^2}{d_{\min}^3} 
    \left( \|\llb p\rrb\|_{l^2} + \frac{C_{tr}^2R^2} {4\mu_{\min}^2} \right) \broken{w}_{H^2}^2
    :=C_1\broken{w}_{H^2}^2.
    \label{ineq:Frechet_T1}
\end{align}

For $T_2$, since
$|\{B_y(r_l)\}|>d_{\min}$,
\begin{align}
    \|T_2\|_{l^2}
    \leq \frac{1}{d_{\min}^2} \|\{w(r_l)\}\|_{l^\infty} 
    \left( \left\| \llb \frac{1}{\mu_l^2} B_y'(r_l)w'(r_l) \rrb \right\|_{l^2} 
    + \left\| \llb \frac{1}{2\mu_l^2} |w'(r_l)|^2 \rrb \right\|_{l^2} \right).
\end{align}
By Lemma~\ref{lemma:derivative_jump},
\begin{align}
    \left\| \llb \frac{1}{\mu_l^2} B_y'(r_l)w'(r_l) \rrb \right\|_{l^2}
    \leq \frac{C_{tr}^2} {2\mu_{\min}^2} \broken{B_y}_{H^2} \broken{w}_{H^2}
    \leq \frac{C_{tr}^2R} {2\mu_{\min}^2} \broken{w}_{H^2},
\end{align}
and
\begin{align}
    \left\| \llb \frac{1}{2\mu_l^2} |w'(r_l)|^2 \rrb \right\|_{l^2}
    \leq \frac{C_{tr}^2} {4\mu_{\min}^2} \broken{w}_{H^2}^2
    \leq \frac{C_{tr}^2\widetilde\rho} {4\mu_{\min}^2} \broken{w}_{H^2}.
\end{align}
Since
\[
    \|\{w(r_l)\}\|_{l^\infty} \leq C_{tr}\broken{w}_{H^2},
\]
we obtain
\begin{align}
    \|T_2\|_{l^2}
    &\leq \frac{C_{tr}^3} {2d_{\min}^2\mu_{\min}^2}
             \left(R+\frac{\widetilde\rho}{2}\right)\broken{w}_{H^2}^2
             \nonumber\\
    &\leq \frac{C_{tr}^3} {2d_{\min}^2\mu_{\min}^2}
             \left(R+\frac12\right)\broken{w}_{H^2}^2
    :=C_2\broken{w}_{H^2}^2. 
    \label{ineq:Frechet_T2}
\end{align}

For $T_3$,
\begin{align}
    \|T_3\|_{l^2} 
    \leq \frac{1}{d_{\min}} \left\| \llb \frac{1}{2\mu_l^2} |w'(r_l)|^2 \rrb \right\|_{l^2}
    \leq \frac{C_{tr}^2} {4d_{\min}\mu_{\min}^2} \broken{w}_{H^2}^2
    :=C_3\broken{w}_{H^2}^2.
    \label{ineq:Frechet_T3}
\end{align}

Combining \eqref{ineq:Frechet_T1},
\eqref{ineq:Frechet_T2}, and
\eqref{ineq:Frechet_T3}, we obtain
\begin{align}
    \|\mathcal R(B_y,w)\|_{l^2}
    &\leq \left( C_1+C_2+C_3 \right) \broken{w}_{H^2}^2
    :=C_\Theta \broken{w}_{H^2}^2.
    \label{ineq:Theta_Frechet_remainder}
\end{align}
Therefore,
\begin{align}
    &\left| \left\langle \mathcal N(B_y+w) - \mathcal N(B_y)
    - D\mathcal N(B_y)[w], v \right\rangle \right|
    \nonumber\\
    &\leq |\epsilon| \|\mathcal R(B_y,w)\|_{l^2} \|\{v'(r_l)\}\|_{l^2}
    + \tau_{\max} \|\mathcal R(B_y,w)\|_{l^2} \|\llb v(r_l)\rrb\|_{l^2} \nonumber\\
    &\leq \left( |\epsilon|+\tau_{\max} \right) C_{tr}C_\Theta \broken{w}_{H^2}^2 \broken{v}_{H^2}.
    \label{ineq:Frechet_pairing}
\end{align}
Taking the supremum over all $v\in V$ satisfying
$\broken{v}_{H^2}\leq1$ gives
\begin{align}
    \left\| \mathcal N(B_y+w) - \mathcal N(B_y) - D\mathcal N(B_y)[w] \right\|_{V'}
    &\leq C \broken{w}_{H^2}^2,
\end{align}
where
\[
    C := \left( |\epsilon|+\tau_{\max} \right) C_{tr}C_\Theta.
\]
Consequently,
\[
    \lim_{\broken{w}_{H^2}\to 0}
    \frac{ \left\| \mathcal N(B_y+w) - \mathcal N(B_y) - D\mathcal N(B_y)[w] \right\|_{V'}}{ \broken{w}_{H^2} } = 0.
\]
Hence $\mathcal N$ is Fr\'echet differentiable at the arbitrary point
$B_y\in S_{R,d_{\min}}$. Since $\mathcal A$ is bounded and linear and
$L$ is fixed, the ambient residual
\[
    F:S_{R,d_{\min}}\to V'
\]
is Fr\'echet differentiable on $S_{R,d_{\min}}$.

Since $\mathcal A$ is linear, the residual remainder equals the
nonlinear remainder:
\begin{align*}
 &\|F(B_y+w)-F(B_y)-DF(B_y)[w]\|_{V'}\\
 &\qquad=\|\mathcal N(B_y+w)-\mathcal N(B_y)-D\mathcal N(B_y)[w]\|_{V'}
 \le C\broken{w}_{H^2}^2.
\end{align*}
The constants $C_1,C_2,C_3$ above depend only on the displayed trace
and admissibility bounds, with $\widetilde\rho\le1$; thus $C$ can be
chosen uniformly for the states and perturbations in
Proposition~\ref{prop:residual_regularity}.
\end{proof}

\subsection{Local Lipschitz continuity of the derivative}
\label{app:proof-local-lipschitz}
Fix a closed ball contained in $S_{R,d_{\min}}$. For all $B_1,B_2$
in this ball, we prove
\[
 \|DF(B_1)-DF(B_2)\|_{\mathcal L(V,V')}
 \leq L\broken{B_1-B_2}_{H^2}.
\]
Restriction gives the corresponding estimate on $K$.
\begin{proof}[Derivative continuity and restriction in Proposition~\ref{prop:residual_regularity}]
Let
\[
    \delta B_y:=B_1-B_2.
\]
For $w\in V$, since
\[
    DF(B_y)[w] = \mathcal A(w)+D\mathcal N(B_y)[w],
\]
and $\mathcal A(w)$ is independent of the base state $B_y$, we have
\[
    \left( DF(B_1)-DF(B_2) \right)[w]
    = \left( D\mathcal N(B_1)-D\mathcal N(B_2) \right)[w].
\]
Moreover, the term
\[
    \sum_{l=1}^{M-1} \llb w'(r_l)\rrb \{v(r_l)\}
\]
in $D\mathcal N(B_y)[w]$ is independent of $B_y$ and therefore
cancels.
Define
\[
    D_w\Theta(B_i) := \left( D_w\Theta_l(B_i) \right)_{l=1}^{M-1},
    \qquad i=1,2.
\]
For $v\in V$, the discrete Cauchy--Schwarz inequality and
Appendix~\ref{app:trace-estimates} give
\begin{align}
    \left| \left\langle \left( DF(B_1)-DF(B_2) \right)[w], v \right\rangle \right|
    &\leq |\epsilon| \left\| D_w\Theta(B_1)-D_w\Theta(B_2) \right\|_{l^2} \left\| \{v'(r_l)\}\right\|_{l^2} \nonumber \\
    &+ \tau_{\max} \left\| D_w\Theta(B_1)-D_w\Theta(B_2) \right\|_{l^2} \left\| \llb v(r_l)\rrb \right\|_{l^2} \nonumber \\
    &\leq \left( |\epsilon|+\tau_{\max} \right) C_{tr} \left\| D_w\Theta(B_1)-D_w\Theta(B_2) \right\|_{l^2} \broken{v}_{H^2}.
    \label{ineq:DF_pairing}
\end{align}
For each interface, formula \eqref{eq:D_w} gives
\begin{align}
    D_w\Theta_l(B_1)-D_w\Theta_l(B_2)
    ={}& \frac{ \llb \frac{1}{\mu_l^2} \delta B_y'(r_l)w'(r_l) \rrb }{ \{B_1(r_l)\} }
    + \left( \frac{1}{\{B_1(r_l)\}} - \frac{1}{\{B_2(r_l)\}} \right) \llb \frac{1}{\mu_l^2} B_2'(r_l)w'(r_l) \rrb
    \nonumber\\
    &- \frac{ \{w(r_l)\} }{ \{B_1(r_l)\}^2 } \llb 
    \frac{1}{2\mu_l^2} \left( |B_1'(r_l)|^2-|B_2'(r_l)|^2 \right) \rrb
    \nonumber\\
    &- \{w(r_l)\} \left( \frac{1}{\{B_1(r_l)\}^2} - \frac{1}{\{B_2(r_l)\}^2} \right)
    \left( \llb p\rrb_l + \llb \frac{1}{2\mu_l^2} |B_2'(r_l)|^2 \rrb \right).
    \label{eq:DTheta_difference}
\end{align}
Denote the four terms on the right-hand side by
$T_{1,l}$, $T_{2,l}$, $T_{3,l}$, and $T_{4,l}$, respectively, and
define
\[
    T_j := \left( T_{j,l} \right)_{l=1}^{M-1},
    \qquad
    j=1,2,3,4.
\]
Then
\begin{align}
    \left\| D_w\Theta(B_1)-D_w\Theta(B_2) \right\|_{l^2}
    \leq{}& \|T_1\|_{l^2} + \|T_2\|_{l^2} + \|T_3\|_{l^2} + \|T_4\|_{l^2}.
    \label{ineq:DTheta_decomposition}
\end{align}

For the first term, since $|\{B_1(r_l)\}|>d_{\min}$,
Lemma~\ref{lemma:derivative_jump} gives
\begin{align}
    \|T_1\|_{l^2}
    \leq \frac{1}{d_{\min}} \left\| \llb \frac{1}{\mu_l^2} \delta B_y'(r_l)w'(r_l) \rrb \right\|_{l^2} 
    \leq \frac{C_{tr}^2} {2d_{\min}\mu_{\min}^2} \broken{\delta B_y}_{H^2} \broken{w}_{H^2}
    :=C_{L,1} \broken{\delta B_y}_{H^2} \broken{w}_{H^2}.
    \label{ineq:Lipschitz_T1}
\end{align}

For the second term,
\begin{align}
    \left\| \frac{1}{\{B_1(r_l)\}} - \frac{1}{\{B_2(r_l)\}} \right\|_{l^\infty}
    \leq \frac{ \|\{\delta B_y(r_l)\}\|_{l^\infty} }{ d_{\min}^2 }
    \leq \frac{C_{tr}}{d_{\min}^2} \broken{\delta B_y}_{H^2}.
    \label{ineq:reciprocal_difference}
\end{align}
Lemma~\ref{lemma:derivative_jump} also gives
\begin{align}
    \left\| \llb \frac{1}{\mu_l^2} B_2'(r_l)w'(r_l) \rrb \right\|_{l^2}
    \leq \frac{C_{tr}^2} {2\mu_{\min}^2} \broken{B_2}_{H^2} \broken{w}_{H^2}
    \leq \frac{C_{tr}^2R} {2\mu_{\min}^2} \broken{w}_{H^2}.
\end{align}
Therefore,
\begin{align}
    \|T_2\|_{l^2}
    \leq \frac{C_{tr}^3R} {2d_{\min}^2\mu_{\min}^2} \broken{\delta B_y}_{H^2} \broken{w}_{H^2}
    :=C_{L,2} \broken{\delta B_y}_{H^2} \broken{w}_{H^2}.
    \label{ineq:Lipschitz_T2}
\end{align}

For the third term, use
\[
    |B_1'|^2-|B_2'|^2
    =\left( B_1'+B_2' \right) \delta B_y'.
\]
Applying Lemma~\ref{lemma:derivative_jump} with
$u=B_1+B_2$ and $v=\delta B_y$, we obtain
\begin{align}
    \left\| \llb \frac{1}{2\mu_l^2} \left( |B_1'(r_l)|^2-|B_2'(r_l)|^2 \right) \rrb \right\|_{l^2}
    &= \frac{1}{2} \left\| \llb \frac{1}{\mu_l^2} \left( B_1'(r_l)+B_2'(r_l) \right) \delta B_y'(r_l) \rrb \right\|_{l^2}
    \nonumber\\
    &\leq \frac{C_{tr}^2} {4\mu_{\min}^2} \broken{B_1+B_2}_{H^2} \broken{\delta B_y}_{H^2}
     \leq \frac{C_{tr}^2R} {2\mu_{\min}^2} \broken{\delta B_y}_{H^2}.
    \label{ineq:quadratic_difference_jump}
\end{align}
Moreover,
\begin{align}
    \left\| \frac{ \{w(r_l)\} }{ \{B_1(r_l)\}^2 } \right\|_{l^\infty}
    &\leq \frac{C_{tr}}{d_{\min}^2} \broken{w}_{H^2}.
\end{align}
It follows that
\begin{align}
    \|T_3\|_{l^2}
    \leq \frac{C_{tr}^3R} {2d_{\min}^2\mu_{\min}^2} \broken{\delta B_y}_{H^2} \broken{w}_{H^2}
    :=C_{L,3} \broken{\delta B_y}_{H^2} \broken{w}_{H^2}.
    \label{ineq:Lipschitz_T3}
\end{align}

For the fourth term, for each interface,
\begin{align}
    \left| \frac{1}{\{B_1(r_l)\}^2} - \frac{1}{\{B_2(r_l)\}^2} \right|
    = \frac{ |\{B_1(r_l)\}-\{B_2(r_l)\}| |\{B_1(r_l)\}+\{B_2(r_l)\}| }{ |\{B_1(r_l)\}|^2 |\{B_2(r_l)\}|^2 }
    \leq \frac{ 2|\{\delta B_y(r_l)\}| }{ d_{\min}^3 }.
\end{align}
Therefore,
\begin{align}
    \left\| \frac{1}{\{B_1(r_l)\}^2} - \frac{1}{\{B_2(r_l)\}^2} \right\|_{l^\infty}
    &\leq \frac{2C_{tr}}{d_{\min}^3} \broken{\delta B_y}_{H^2}.
\end{align}
Consequently,
\begin{align}
    \left\| \{w(r_l)\} \left( \frac{1}{\{B_1(r_l)\}^2} - \frac{1}{\{B_2(r_l)\}^2} \right) \right\|_{l^\infty}
    \leq \frac{2C_{tr}^2}{d_{\min}^3} \broken{\delta B_y}_{H^2} \broken{w}_{H^2}.
    \label{ineq:inverse_square_difference}
\end{align}
By Lemma~\ref{lemma:derivative_jump},
\begin{align}
    \left\| \llb p\rrb_l + \llb \frac{1}{2\mu_l^2} |B_2'(r_l)|^2 \rrb \right\|_{l^2}
    \leq \|\llb p\rrb\|_{l^2}
    + \frac{C_{tr}^2} {4\mu_{\min}^2} \broken{B_2}_{H^2}^2 
    \leq \|\llb p\rrb\|_{l^2} + \frac{C_{tr}^2R^2} {4\mu_{\min}^2}.
\end{align}
Hence,
\begin{align}
    \|T_4\|_{l^2} 
    \leq \frac{2C_{tr}^2}{d_{\min}^3} \left( \|\llb p\rrb\|_{l^2} + \frac{C_{tr}^2R^2} {4\mu_{\min}^2} \right) \broken{\delta B_y}_{H^2} \broken{w}_{H^2}
    :=C_{L,4} \broken{\delta B_y}_{H^2} \broken{w}_{H^2}.
    \label{ineq:Lipschitz_T4}
\end{align}

Combining \eqref{ineq:Lipschitz_T1}, \eqref{ineq:Lipschitz_T2}, \eqref{ineq:Lipschitz_T3}, and
\eqref{ineq:Lipschitz_T4}, we obtain
\begin{align}
    \left\| D_w\Theta(B_1)-D_w\Theta(B_2) \right\|_{l^2}
    \leq \left( C_{L,1} + C_{L,2} + C_{L,3} + C_{L,4} \right) \broken{\delta B_y}_{H^2} \broken{w}_{H^2}
    :=C_L \broken{\delta B_y}_{H^2} \broken{w}_{H^2}.
    \label{ineq:DTheta_Lipschitz}
\end{align}
Substituting \eqref{ineq:DTheta_Lipschitz} into
\eqref{ineq:DF_pairing}, and using $|\epsilon|\leq1$, gives
\begin{align}
    \left| \left\langle \left( DF(B_1)-DF(B_2) \right)[w], v \right\rangle \right|
    &\leq L \broken{\delta B_y}_{H^2} \broken{w}_{H^2} \broken{v}_{H^2},
\end{align}
where
\[
    L := \left( 1+\tau_{\max} \right) C_{tr}C_L.
\]
Taking the supremum over all $v\in V$ satisfying
$\broken{v}_{H^2}\leq1$ gives
\begin{align}
    \left\| \left( DF(B_1)-DF(B_2) \right)[w] \right\|_{V'}
    &\leq L \broken{\delta B_y}_{H^2} \broken{w}_{H^2}.
\end{align}
Taking the supremum over all $w\in V$ satisfying
$\broken{w}_{H^2}\leq1$ gives
\[
    \|DF(B_1)-DF(B_2)\|_{\mathcal L(V,V')} \leq L\broken{B_1-B_2}_{H^2}.
\]

This proves continuity of the ambient derivative. For restriction to
the constrained space, every $q\in V'$ satisfies
\[
 \|q|_K\|_{K'}
 =\sup_{\substack{v\in K\\\broken{v}_{H^2}\le1}}|\langle q,v\rangle|
 \le\sup_{\substack{v\in V\\\broken{v}_{H^2}\le1}}|\langle q,v\rangle|
 =\|q\|_{V'}.
\]
Applying this inequality to the remainder and to each derivative
difference gives
\begin{align*}
 \|F(B_y+w)-F(B_y)-DF(B_y)[w]\|_{K'}
     &\le C\broken{w}_{H^2}^2,\\
 \|DF(B_1)-DF(B_2)\|_{\mathcal L(K,K')}
     &\le L\broken{B_1-B_2}_{H^2}.
\end{align*}
Translation by $B_y^*$ identifies the relatively open domain with
an open subset of $K$. The first estimate, divided by
$\broken{w}_{H^2}$, establishes the constrained Fr\'echet derivative;
the second proves its continuity. This completes the proof of
Proposition~\ref{prop:residual_regularity}.
\end{proof}

\subsection{Constrained domain and consistency}
\label{app:proof-domain-consistency}
\begin{proof}[Proof of Lemma~\ref{lemma:domain_consistency}]
By Lemma~\ref{lemma:endpoint}, for every $w\in V$,
\begin{align*}
 |DG_l[w]|&\le\sqrt{2}C_{\rm end}\broken{w}_{H^2},\\
 |DH_l[w]|&\le
   \left(1+\left|\frac{R_0}{a}\frac{\mu_l}{\iota_l^-}\right|\right)
        C_{\rm end}\broken{w}_{H^2}.
\end{align*}
Thus $K$ is an intersection of kernels of bounded linear functionals,
so it is closed. Affineness gives
$G_l(B_y^*+w)=DG_l[w]$ and $H_l(B_y^*+w)=DH_l[w]$.
For $\broken{B_y-B_y^*}_{H^2}\le\rho$ with $\rho$ as in
\eqref{eq:admissible_radius}, the trace estimate gives
\begin{align*}
 \broken{B_y}_{H^2}&\le\broken{B_y^*}_{H^2}+\rho<R,\\
 |\{B_y(r_l)\}|&\ge|\{B_y^*(r_l)\}|-C_{tr}\rho>d_{\min}.
\end{align*}
The same construction applies at every point of $S_{R,d_{\min}}$.
Hence this set is open in $V$, and $U(B_y^*)$ is relatively open in
$B_y^*+K$.

For the consistency statement, regional integration by parts yields,
for any $B_y,v\in V$,
\begin{equation}
\begin{split}
 \sum_{l=1}^M\int_{\Omega_l}B_y'v'\,\diff x
 ={}&-\sum_{l=1}^M\int_{\Omega_l}B_y''v\,\diff x
       -\sum_{l=1}^{M-1}\llb B_y'(r_l)v(r_l)\rrb\\
    &+B_y'(r_M)v(r_M)-B_y'(r_0)v(r_0).
\end{split}
\label{eq:regional_ibp_identity}
\end{equation}
The product identity
\[
 \llb B_y'(r_l)v(r_l)\rrb
 =\{B_y'(r_l)\}\llb v(r_l)\rrb
       +\llb B_y'(r_l)\rrb\{v(r_l)\}
\]
cancels the derivative consistency terms in $a_{lin}+a_{nl}$.
At a strong equilibrium,
\[
 \llb |B_y^*(r_l)|^2/2\rrb
 =\{B_y^*(r_l)\}\llb B_y^*(r_l)\rrb,
\]
so force balance and the nonzero averages imply
$\llb B_y^*(r_l)\rrb+\Theta_l(B_y^*)=0$.
The remaining interface terms therefore vanish. The endpoint terms
cancel against $L(v)$, and the regional equation gives
\[
 \langle F(B_y^*),v\rangle
 =\sum_{l=1}^M\int_{\Omega_l}
       \bigl(-(B_{y,l}^*)''-\mu_l^2B_{y,l}^*\bigr)v_l\,\diff x=0.
\]
This holds for every $v\in V$, in particular for $v\in K$.
\end{proof}

\subsection{Proof of regional solvability and stability}
\label{app:proof-regional-solvability}
\begin{proof}[Proof of Lemma~\ref{lemma:strong_isomorphism}]
Fix $f=(f_1,\ldots,f_M)\in X$ and a region
$\Omega_l=(r_{l-1},r_l)$, with $h_l=r_l-r_{l-1}$.
Define the particular solution
\begin{equation}
 z_l(x):=-\frac{1}{|\mu_l|}\int_{r_{l-1}}^x
       \sin\bigl(|\mu_l|(x-s)\bigr)f_l(s)\,\diff s.
 \label{eq:regional_particular_solution}
\end{equation}
Its weak derivatives satisfy
\begin{align}
 z_l'(x)&=-\int_{r_{l-1}}^x
            \cos\bigl(|\mu_l|(x-s)\bigr)f_l(s)\,\diff s,
 \label{eq:regional_particular_derivative}\\
 z_l''(x)&=-f_l(x)-\mu_l^2z_l(x).
 \label{eq:regional_particular_equation}
\end{align}
Consequently, $z_l(r_{l-1}^+)=z_l'(r_{l-1}^+)=0$ and
$-z_l''-\mu_l^2z_l=f_l$. Cauchy--Schwarz gives
\begin{align}
 \|z_l\|_{L^2(\Omega_l)}
    &\le\frac{h_l}{|\mu_l|}\|f_l\|_{L^2(\Omega_l)},
 &\|z_l'\|_{L^2(\Omega_l)}
    &\le h_l\|f_l\|_{L^2(\Omega_l)},\nonumber\\
 \|z_l''\|_{L^2(\Omega_l)}
    &\le(1+|\mu_l|h_l)\|f_l\|_{L^2(\Omega_l)}.
 \label{ineq:regional_particular_bound}
\end{align}
In particular, $z_l\in H^2(\Omega_l)$ and
\[
 \|z_l\|_{H^2(\Omega_l)}\le C_{z,l} \|f_l\|_{L^2(\Omega_l)},
 \qquad
 C_{z,l}:=\left(\frac{h_l^2}{\mu_l^2}+h_l^2
                    +(1+|\mu_l|h_l)^2\right)^{1/2}.
\]

Every regional solution is obtained by adding a homogeneous solution:
\begin{equation}
 w_l(x)=z_l(x)+C_l\cos\bigl(|\mu_l|(x-r_{l-1})\bigr)
                 +D_l\sin\bigl(|\mu_l|(x-r_{l-1})\bigr).
 \label{eq:regional_forced_solution}
\end{equation}
The homogeneous constraints $DG_l[w]=DH_l[w]=0$
and the zero left traces of $z_l$ imply that the coefficients satisfy
\begin{equation}
 \mathsf M_l\begin{pmatrix}C_l\\D_l\end{pmatrix}
 =\begin{pmatrix}
    -z_l(r_l^-)\\
    -z_l'(r_l^-)+\displaystyle\frac{R_0}{a}
                   \frac{\mu_l}{\iota_l^-}z_l(r_l^-)
   \end{pmatrix},
 \label{eq:regional_forced_constraint_system}
\end{equation}
where
\[
 \mathsf M_l:=
 \begin{pmatrix}
  \cos(|\mu_l|h_l)-1 & \sin(|\mu_l|h_l)\\[0.4em]
  -|\mu_l|\sin(|\mu_l|h_l)
    -\displaystyle\frac{R_0}{a}\frac{\mu_l}{\iota_l^-}
       \cos(|\mu_l|h_l)
  &|\mu_l|\cos(|\mu_l|h_l)
    -\displaystyle\frac{R_0}{a}\frac{\mu_l}{\iota_l^-}
       \sin(|\mu_l|h_l)
 \end{pmatrix}.
\]
A direct calculation gives
\[
 \det\mathsf M_l
 =|\mu_l|\bigl(1-\cos(|\mu_l|h_l)\bigr)
   +\frac{R_0}{a}\frac{\mu_l}{\iota_l^-}\sin(|\mu_l|h_l)
 =\Delta_l.
\]
Thus \eqref{eq:regional_forced_constraint_system} has a unique solution
when $\Delta_l\ne0$.

To obtain an explicit stability bound, the endpoint estimates from
\eqref{eq:regional_particular_solution}--\eqref{eq:regional_particular_derivative}
give
\[
 |z_l(r_l^-)|\le\frac{\sqrt{h_l}}{|\mu_l|}\|f_l\|_{L^2(\Omega_l)},
 \qquad
 |z_l'(r_l^-)|\le\sqrt{h_l}\|f_l\|_{L^2(\Omega_l)}.
\]
Therefore the Euclidean norm of the right-hand side of
\eqref{eq:regional_forced_constraint_system} is bounded by
$\gamma_l\|f_l\|_{L^2(\Omega_l)}$, where
\[
 \gamma_l:=\sqrt{h_l}\left[
  \frac{1}{\mu_l^2}
  +\left(1+\frac{R_0}{a|\iota_l^-|}\right)^2
 \right]^{1/2}.
\]
Since a two-by-two matrix and its adjugate have the same Frobenius
norm,
\begin{equation}
 (|C_l|^2+|D_l|^2)^{1/2}
 \le\frac{\|\mathsf M_l\|_{\mathrm F}}{|\Delta_l|}
       \gamma_l\|f_l\|_{L^2(\Omega_l)}.
 \label{ineq:regional_coefficient_bound}
\end{equation}
For the homogeneous part of \eqref{eq:regional_forced_solution},
the pointwise Cauchy--Schwarz inequality, applied also to its first
and second derivatives, yields
\[
 \|w_l-z_l\|_{H^2(\Omega_l)}
 \le\sqrt{h_l(1+\mu_l^2+\mu_l^4)}
             (|C_l|^2+|D_l|^2)^{1/2}.
\]
Combining the last estimate with
\eqref{ineq:regional_particular_bound} and
\eqref{ineq:regional_coefficient_bound} gives
\begin{align}
 \|w_l\|_{H^2(\Omega_l)}
    &\le C_{H,l}\|f_l\|_{L^2(\Omega_l)},
 \label{ineq:regional_h2_stability}\\
 C_{H,l}&:=C_{z,l}+\sqrt{h_l(1+\mu_l^2+\mu_l^4)}
             \frac{\|\mathsf M_l\|_{\mathrm F}}{|\Delta_l|}\gamma_l.
 \nonumber
\end{align}
Constructing $w_l$ in every region gives $w\in K$ with
$\mathcal{H}w=f$. With $C_H:=\max_{1\le l\le M}C_{H,l}$, we square \eqref{ineq:regional_h2_stability} and sum over \(l\) to obtain
\[
 \broken{w}_{H^2}^2
 \le C_H^2\sum_{l=1}^M\|f_l\|_{L^2(\Omega_l)}^2
 =C_H^2\|f\|_X^2.
\]
If $f=0$, then $z_l=0$ and
\eqref{eq:regional_forced_constraint_system} gives $C_l=D_l=0$ in
each region, proving uniqueness. Finally,
\[
 \|\mathcal{H}w\|_X
 \le (1+\mu_{\max}^2)\broken{w}_{H^2},\qquad w\in V,
\]
proves boundedness of $\mathcal{H}:V\to X$. Together with existence and
uniqueness on $K$, this establishes the isomorphism
$\mathcal{H}|_K:K\to X$. The displayed expression for
$C_{H,l}$ makes its dependence on the regional lengths, parameters,
and the distance from $\Delta_l=0$ explicit.
\end{proof}

\begin{proof}[Proof of the equilibrium identity]
Let $B_y^*$ satisfy \eqref{eq:reduced} and
\eqref{eq:affine_constraints}. Its regional solution gives the endpoint identity
\[
 B_{y,l}^*(r_{l-1}^+)
 =\cos(|\mu_l|h_l)B_{y,l}^*(r_l^-)
  -\frac{\sin(|\mu_l|h_l)}{|\mu_l|}(B_{y,l}^*)'(r_l^-).
\]
Substituting the constraint $H_l(B_y^*)=0$ and rearranging yields
\begin{align*}
 \Delta_l B_{y,l}^*(r_l^-)
 &=|\mu_l|\bigl(B_{y,l}^*(r_l^-)-B_{y,l}^*(r_{l-1}^+)\bigr)\\
 &=\frac{|\mu_l|\mu_l}{2\pi a}\psi_l^t,
\end{align*}
where the last equality uses $G_l(B_y^*)=0$. Thus
$\mu_l\psi_l^t\ne0$ implies $\Delta_l\ne0$. This argument uses the
existence of the stated strong equilibrium; it does not impose an
invertibility assumption on the weak Helmholtz operator.
\end{proof}

\subsection{Volume and trace decomposition}
\label{app:proof-residual-decomposition}
\begin{proof}[Proof of Lemma~\ref{lemma:residual_decomposition}]
Applying \eqref{eq:regional_ibp_identity} to $a_{lin}+a_{nl}-L$
and collecting the coefficients of $q_l(v)$ gives
\begin{align*}
 \langle F(B_y),v\rangle
 ={}&\sum_{l=1}^M\int_{\Omega_l}
          (-B_{y,l}''-\mu_l^2B_{y,l})v_l\,\diff x\\
 &+\sum_{l=1}^{M-1}
       \bigl(\llb B_y(r_l)\rrb+\Theta_l(B_y)\bigr)q_l(v)\\
 &+\bigl(B_y(r_0)-B_y^*(r_0)\bigr)q_0(v)
       +\bigl(B_y(r_M)-B_y^*(r_M)\bigr)q_M(v).
\end{align*}
This proves \eqref{eq:residual_density_trace_split}.

For $f\in X$ and $v\in K$, Cauchy--Schwarz gives
\[
 |\langle I_X f,v\rangle|
 \le\|f\|_X\broken{v}_{L^2}
 \le\|f\|_X\broken{v}_{H^2},
\]
hence $\|I_X f\|_{K'}\le\|f\|_X$.
Suppose $I_X f+q=0$ for some $q\in Q$. Fix a region and take
$v_l=\varphi\in C_c^\infty(\Omega_l)$, with $v_j=0$ for $j\ne l$.
All endpoint traces of $v$ vanish, so $v\in K$ and $q(v)=0$. Thus
\[
 \int_{\Omega_l}f_l\varphi\,\diff x=0
       \qquad\hbox{for every }\varphi\in C_c^\infty(\Omega_l).
\]
It follows that $f_l=0$ almost everywhere in every region, and then
$q=0$. This proves injectivity of $I_X$ and $I_X(X)\cap Q=\{0\}$.

The map $(f,q)\mapsto I_X f+q$ identifies $Y$, with the norm
\eqref{def:strong_residual_norm}, isometrically with $X\times Q$.
Since $X$ is complete and $Q$ is finite dimensional, $Y$ is complete.
Finally,
\[
 \|I_X f+q\|_{K'}\le\|f\|_X+\|q\|_{K'}
     \le\sqrt{2}\|I_X f+q\|_Y,\qquad
 \|f\|_X\le\|I_X f+q\|_Y.
\]
\end{proof}

\subsection{Regularity in the stronger residual norm}
\label{app:proof-strong-residual-regularity}
\begin{proof}[Proof of Proposition~\ref{prop:strong_residual_regularity}]
For $B_y\in U(B_y^*)$ and $w\in K$, differentiate the trace coefficients:
\begin{align*}
 D\mathcal{R}_{\mathrm{tr}}(B_y)[w]={}&\sum_{l=1}^{M-1}
     \bigl(\llb w(r_l)\rrb+D_w\Theta_l(B_y)\bigr)q_l
                 +w(r_0)q_0+w(r_M)q_M.
\end{align*}
The trace estimates in Appendix~\ref{app:trace-estimates} and
Lemma~\ref{lemma:bounded_DN} give, for all $v\in K$,
\[
 |\langle D\mathcal{R}_{\mathrm{tr}}(B_y)[w],v\rangle|
 \le C_{D\mathcal{R}_{\mathrm{tr}}}\broken{w}_{H^2}\broken{v}_{H^2},
\]
where one may take
\[
 C_{D\mathcal{R}_{\mathrm{tr}}}:=(|\epsilon|+\tau_{\max})
          \bigl(C_{tr}^2+C_{tr}C_{D\Theta}+C_{\rm end}^2\bigr).
\]
The candidate derivative into $Y$ is therefore
\[
 DF(B_y)[w]=I_X \mathcal{H}w+D\mathcal{R}_{\mathrm{tr}}(B_y)[w],
\]
and it is bounded because
\begin{align*}
 \|DF(B_y)[w]\|_Y^2
 &=\|\mathcal{H}w\|_X^2+\|D\mathcal{R}_{\mathrm{tr}}(B_y)[w]\|_{K'}^2\\
 &\le\bigl((1+\mu_{\max}^2)^2+C_{D\mathcal{R}_{\mathrm{tr}}}^2\bigr)\broken{w}_{H^2}^2.
\end{align*}

Let $\mathcal E(B_y,w):=F(B_y+w)-F(B_y)-DF(B_y)[w]$.
Linearity of $\mathcal{H}$ makes its volume density zero, so
$\mathcal E(B_y,w)\in Q$. Consequently,
\[
 \|\mathcal E(B_y,w)\|_Y=\|\mathcal E(B_y,w)\|_{K'}
       \le C\broken{w}_{H^2}^2
\]
by Proposition~\ref{prop:residual_regularity}. Dividing by
$\broken{w}_{H^2}$ and taking the limit proves Fr\'echet
differentiability into $Y$.
Likewise, the volume density of
$(DF(B_1)-DF(B_2))[w]$ vanishes. Hence
\begin{align*}
 \|(DF(B_1)-DF(B_2))[w]\|_Y
 &=\|(DF(B_1)-DF(B_2))[w]\|_{K'}\\
 &\le L\broken{B_1-B_2}_{H^2}\broken{w}_{H^2}.
\end{align*}
Taking the supremum over $\broken{w}_{H^2}\le1$ in $K$ proves
\eqref{eq:strong_residual_derivative_lipschitz} and continuity of $DF$.
\end{proof}

\pagebreak
\frenchspacing
\printbibliography[heading=bibintoc]
\end{document}

%% file: preamble_arxiv.tex
\usepackage{iftex}
\ifPDFTeX
    \usepackage[T1]{fontenc}
    \usepackage[utf8]{inputenc}
    \DeclareUnicodeCharacter{2010}{-}
\else
    \usepackage{fontspec}
\fi
\usepackage{amsfonts,amssymb,amsmath,bm}
\usepackage{graphicx}
\usepackage{microtype}
\newcommand*\diff{\mathop{}\!\mathrm{d}}

\usepackage{indentfirst} 
\usepackage{algorithm}
\usepackage{algpseudocode}
\usepackage{mathtools}
\usepackage{array}
\usepackage{url}
\usepackage{footmisc}
\usepackage[toc,page]{appendix}
\usepackage{tikz}
\usetikzlibrary{decorations, calligraphy, decorations.markings}
\usetikzlibrary{calc,arrows.meta,positioning}
\usepackage{physics}
\usepackage{cases}
\usepackage{stmaryrd}
\SetSymbolFont{stmry}{bold}{U}{stmry}{m}{n}
\usepackage{amssymb}
\newcommand{\llb}{\llbracket}
\newcommand{\rrb}{\rrbracket}
\usepackage{bm}
\usepackage{mathrsfs}
\usepackage{amsthm}
\usepackage{enumitem}
\usepackage{comment}
\usepackage{xcolor}

\usepackage{float}
\usepackage{subfig}
\usepackage{stackengine,scalerel}
\newcommand\altPhi{\ThisStyle{\ensurestackMath{
  \stackengine{-.6\LMpt}{%
  \stackengine{-.7\LMpt}{\SavedStyle\Phi}{\rule{.5\LMex}{.7\LMpt}\kern.01ex}
    {U}{c}{F}{F}{S}}%
  {\rule{.5\LMex}{.7\LMpt}\kern.01ex}{O}{c}{F}{F}{S}}}%
}
\usepackage[backend=biber,sorting=ynt]{biblatex}
\theoremstyle{definition}

\newtheorem{theorem}[subsubsection]{Theorem}
\newtheorem{lemma}[subsubsection]{Lemma}

\newtheorem{proposition}[subsubsection]{Proposition}

\theoremstyle{remark}
\newtheorem{remark}[subsubsection]{Remark}

\makeatletter
\newcommand{\iotas}{{\mathpalette\iotas@\relax}}
\newcommand{\iotas@}[2]{
  \raisebox{-0.45\height}[0pt][0pt]{%
    \rotatebox[origin=Bl]{15}{$\m@th#1{\mkern-1mu\mathchar'26}$}%
  }%
  \mkern-9.5mu\nonscript\mkern-1mu
  \iota
  \mkern1mu
}
\newcommand{\broken}[1]{{\left\vert\kern-0.25ex\left\vert\kern-0.25ex\left\vert #1 
    \right\vert\kern-0.25ex\right\vert\kern-0.25ex\right\vert}}

\makeatother

\usepackage{hyperref}
\hypersetup{
    colorlinks=true,
    linkcolor=blue,
    citecolor=blue,
    urlcolor=blue,
    pdftitle={Discontinuous Galerkin Method for MRxMHD in Cartesian Slabs},
    pdfauthor={Rongping Tang, Kenneth Duru, Dean Muir, Matthew Hole, Arash Tavassoli}
}

%% file: slab_mrxmhd_geometry.tex
\begin{tikzpicture}[scale=0.95,>=Latex,line join=round,line cap=round]

    \def\H{2.6}
    \def\D{1.15}
    \def\dx{0.95}
    \def\dy{0.65}

    \def\xA{0.0}
    \def\xB{2.0}
    \def\xC{4.1}
    \def\xD{6.2}
    \def\xE{8.2}
    \def\xF{10.2}

    \fill[blue!10]
        (\xA,0) -- (\xB,0) -- (\xB,\H) -- (\xA,\H) -- cycle;
    \fill[blue!16]
        (\xA,\H) -- (\xB,\H) -- ($(\xB,\H)+(\dx,\dy)$) -- ($(\xA,\H)+(\dx,\dy)$) -- cycle;
    \fill[blue!13]
        (\xB,0) -- (\xB,\H) -- ($(\xB,\H)+(\dx,\dy)$) -- ($(\xB,0)+(\dx,\dy)$) -- cycle;

    \draw[thick]
        (\xA,0) -- (\xB,0) -- (\xB,\H) -- (\xA,\H) -- cycle;
    \draw[thick]
        (\xA,\H) -- ($(\xA,\H)+(\dx,\dy)$);
    \draw[thick]
        (\xB,\H) -- ($(\xB,\H)+(\dx,\dy)$);
    \draw[thick]
        (\xB,0) -- ($(\xB,0)+(\dx,\dy)$);
    \draw[thick]
        ($(\xA,\H)+(\dx,\dy)$) -- ($(\xB,\H)+(\dx,\dy)$) -- ($(\xB,0)+(\dx,\dy)$);

    \fill[blue!8]
        (\xB,0) -- (\xC,0) -- (\xC,\H) -- (\xB,\H) -- cycle;
    \fill[blue!14]
        (\xB,\H) -- (\xC,\H) -- ($(\xC,\H)+(\dx,\dy)$) -- ($(\xB,\H)+(\dx,\dy)$) -- cycle;
    \fill[blue!11]
        (\xC,0) -- (\xC,\H) -- ($(\xC,\H)+(\dx,\dy)$) -- ($(\xC,0)+(\dx,\dy)$) -- cycle;

    \draw[thick]
        (\xB,0) -- (\xC,0) -- (\xC,\H) -- (\xB,\H);
    \draw[thick]
        (\xC,\H) -- ($(\xC,\H)+(\dx,\dy)$);
    \draw[thick]
        (\xC,0) -- ($(\xC,0)+(\dx,\dy)$);
    \draw[thick]
        ($(\xB,\H)+(\dx,\dy)$) -- ($(\xC,\H)+(\dx,\dy)$) -- ($(\xC,0)+(\dx,\dy)$);

    \fill[blue!10]
        (\xC,0) -- (\xD,0) -- (\xD,\H) -- (\xC,\H) -- cycle;
    \fill[blue!16]
        (\xC,\H) -- (\xD,\H) -- ($(\xD,\H)+(\dx,\dy)$) -- ($(\xC,\H)+(\dx,\dy)$) -- cycle;
    \fill[blue!13]
        (\xD,0) -- (\xD,\H) -- ($(\xD,\H)+(\dx,\dy)$) -- ($(\xD,0)+(\dx,\dy)$) -- cycle;

    \draw[thick]
        (\xC,0) -- (\xD,0) -- (\xD,\H) -- (\xC,\H);
    \draw[thick]
        (\xD,\H) -- ($(\xD,\H)+(\dx,\dy)$);
    \draw[thick]
        (\xD,0) -- ($(\xD,0)+(\dx,\dy)$);
    \draw[thick]
        ($(\xC,\H)+(\dx,\dy)$) -- ($(\xD,\H)+(\dx,\dy)$) -- ($(\xD,0)+(\dx,\dy)$);

    \fill[gray!12]
        (\xE,0) -- (\xF,0) -- (\xF,\H) -- (\xE,\H) -- cycle;
    \fill[gray!18]
        (\xE,\H) -- (\xF,\H) -- ($(\xF,\H)+(\dx,\dy)$) -- ($(\xE,\H)+(\dx,\dy)$) -- cycle;
    \fill[gray!15]
        (\xF,0) -- (\xF,\H) -- ($(\xF,\H)+(\dx,\dy)$) -- ($(\xF,0)+(\dx,\dy)$) -- cycle;

    \draw[thick]
        (\xE,0) -- (\xF,0) -- (\xF,\H) -- (\xE,\H) -- cycle;
    \draw[thick]
        (\xE,\H) -- ($(\xE,\H)+(\dx,\dy)$);
    \draw[thick]
        (\xF,\H) -- ($(\xF,\H)+(\dx,\dy)$);
    \draw[thick]
        (\xF,0) -- ($(\xF,0)+(\dx,\dy)$);
    \draw[thick]
        ($(\xE,\H)+(\dx,\dy)$) -- ($(\xF,\H)+(\dx,\dy)$) -- ($(\xF,0)+(\dx,\dy)$);

    \draw[thick] (\xB,0) -- (\xB,\H);
    \draw[thick] (\xC,0) -- (\xC,\H);
    \draw[thick] (\xD,0) -- (\xD,\H);
    \draw[thick,dashed] (\xE,0) -- (\xE,\H);
    \draw[thick] (\xF,0) -- (\xF,\H);

    \node[anchor=south,xshift=2.5mm]
        at ({(\xA+\xB+\dx)/2},{\H+\dy+0.35})
        {$\mathcal P_1$};
    \node[anchor=south,xshift=2.5mm]
        at ({(\xB+\xC+\dx)/2},{\H+\dy+0.35})
        {$\mathcal P_2$};
    \node[anchor=south,xshift=2.5mm]
        at ({(\xC+\xD+\dx)/2},{\H+\dy+0.35})
        {$\mathcal P_M$};
    \node[anchor=south,xshift=2.5mm]
        at ({(\xE+\xF+\dx)/2},{\H+\dy+0.35})
        {$\mathcal V$};

    \node[below] at (\xA,0) {$r_0$};
    \node[below] at (\xB,0) {$r_1$};
    \node[below] at (\xC,0) {$r_2$};
    \node[below] at (\xD,0) {$r_M$};
    \node[below] at (\xF,0) {$r_{\mathrm{wall}}$};

    \node at ({(\xC+\xD)/2},1.25) {$\cdots$};

    \draw[->,very thick,blue!70!black] (0.45,0.55) -- +(0.45,0.55);
    \draw[->,very thick,blue!70!black] (0.55,1.25) -- +(0.55,0.45);
    \draw[->,very thick,blue!70!black] (0.45,1.95) -- +(0.65,0.20);
    \draw[->,very thick,blue!70!black] (1.25,0.55) -- +(0.65,0.20);
    \draw[->,very thick,blue!70!black] (1.20,1.25) -- +(0.70,0.05);
    \draw[->,very thick,blue!70!black] (1.20,1.95) -- +(0.60,-0.10);

    \draw[->,very thick,blue!70!black] (2.45,0.55) -- +(0.70,0.10);
    \draw[->,very thick,blue!70!black] (2.45,1.25) -- +(0.65,0.00);
    \draw[->,very thick,blue!70!black] (2.45,1.95) -- +(0.55,-0.15);
    \draw[->,very thick,blue!70!black] (3.25,0.55) -- +(0.50,0.45);
    \draw[->,very thick,blue!70!black] (3.25,1.25) -- +(0.40,0.55);
    \draw[->,very thick,blue!70!black] (3.25,1.95) -- +(0.30,0.60);

    \draw[->,very thick,blue!70!black] (4.85,0.55) -- +(0.55,-0.30);
    \draw[->,very thick,blue!70!black] (4.90,1.25) -- +(0.65,-0.10);
    \draw[->,very thick,blue!70!black] (4.95,1.95) -- +(0.65,0.05);
    \draw[->,very thick,blue!70!black] (5.65,0.55) -- +(0.40,0.45);
    \draw[->,very thick,blue!70!black] (5.70,1.25) -- +(0.35,0.55);
    \draw[->,very thick,blue!70!black] (5.75,1.95) -- +(0.25,0.60);

    \draw[->,very thick,black!70] (8.55,0.65) -- +(0.85,0.00);
    \draw[->,very thick,black!70] (8.55,1.30) -- +(0.85,0.00);
    \draw[->,very thick,black!70] (8.55,1.95) -- +(0.85,0.00);

    \draw[->,thick] (\xA,-0.85) -- (\xF+0.8,-0.85);
    \node[right] at (\xF+0.8,-0.85) {$x$};

\end{tikzpicture}